\documentclass[10pt, reqno]{amsart}                  
\usepackage{indentfirst}       
\usepackage{amsmath,amssymb,latexsym,esint,cite,mathrsfs}
\usepackage{verbatim,wasysym} 
\usepackage[left=2.4cm,right=2.4cm,top=2.6cm,bottom=2.6cm]{geometry}
\usepackage{tikz,enumitem,graphicx, subfig, microtype, color}
\usepackage{epic,eepic}
\usepackage[colorlinks=true,urlcolor=blue,    citecolor=red,linkcolor=blue,
linktocpage,pdfpagelabels,  bookmarksnumbered,bookmarksopen]{hyperref}
\usepackage[english]{babel}
\usepackage[T1]{fontenc}
\numberwithin{equation}{section}
\newtheorem{theorem}{Theorem}[section]
\newtheorem{lemma}[theorem]{Lemma}
\newtheorem{proposition}[theorem]{Proposition}

\theoremstyle{definition}

\theoremstyle{remark}
\newtheorem{remark}[theorem]{Remark}
\newtheorem*{remark*}{Remark}

\begin{document}
\title[Fractional MEMS equations]
{Regularity of stable and extremal solutions\\
	to fractional MEMS equations}     
   
\author[S.\ Zhang, T.\ Zhong, 
J.\ Wang, J.\ Chen]{\large $\mathrm{Shuijin~Zhang}$$^{\ast}$,~$\mathrm{Tao~Zhong}$,~$\mathrm{Jialin~Wang}$,~$\mathrm{Jianbin~Chen}$}
\address{Department of Mathematics,
	Gannan Normal University,
	Ganzhou, Jiangxi 341000,
	People's Republic of China}

\email{zhangshuijin@gnnu.edu.cn (S. Zhang)}
\email{2832996725@qq.com (T. Zhong)}
\email{wangjialin@gnnu.edu.cn (J. Wang)}
\email{1776890353@qq.com (J. Chen)}

\thanks{\textsuperscript{*}Corresponding author:
	Shuijin Zhang
	(\texttt{zhangshuijin@gnnu.edu.cn})}

   
\begin{abstract} 
We consider stable solutions of $(-\Delta)^s u=\lambda f(u)$, where
$0<s<1$, $0\le u<1$, and $f$ is a nonnegative nondecreasing function
such that $F(t)=\int_0^t f(r)\,dr\to\infty$ as $t\uparrow1$.
For the restricted fractional Laplacian we establish an interior a priori
bound for $F(u)$ under the assumption
$\underline\gamma=\liminf_{t\uparrow1}ff''/(f')^2>1$ in dimensions
$n<2s(2+\sqrt{\underline\gamma})$. The bound holds for all exterior
values in $[0,1]$ and for the parameter in any compact subset of $(0,\infty)$.
If the nonlinearity is positive and convex and the exterior values vanish,
we obtain a global bound in the same dimensions, and also for $n<3s$
without the assumption on $\underline\gamma$.

In the unit ball we prove that every regular radially nonincreasing
stable solution satisfies $\lambda F(\|u\|_\infty)\le C_{n,s}$ in
dimensions $2\le n\le6$ for all $0<s<1$. Here we need only assume,
in addition to our initial hypotheses, the $C^1$ regularity of $f$.
The proof uses a weighted integral estimate for the right-hand side
and an estimate for the oscillation of the solution about its value at
the origin. For positive convex nonlinearities our global and radial
estimates yield the regularity of the extremal solution.
\end{abstract}

\maketitle
%
%\medskip
\setlength{\parindent}{2em}     

%\tableofcontents
\section{Introduction and main results}
\label{sec:introduction}

We consider the fractional semilinear problem
\begin{equation}\label{eq:main-model}
	\begin{cases}
		(-\Delta)^s u=\lambda f(u)&\text{in }\Omega,\\
		u=0&\text{in }\mathbb R^n\setminus\Omega,\\
		0\le u<1&\text{in }\Omega,
	\end{cases}
	\qquad 0<s<1,\quad\lambda>0,
\end{equation}
where $\Omega$ is a bounded $C^{1,1}$ domain in $\mathbb R^n$ and
\begin{equation}\label{eq:singular-data}
	f:[0,1)\longrightarrow[0,\infty),\qquad f'\ge0,
	\qquad F(t):=\int_0^t f(\tau)\,d\tau\longrightarrow+\infty
	\quad\text{as }t\uparrow1.
\end{equation}
In particular, $f(t)\to+\infty$. The model example is
$f(t)=(1-t)^{-p}$ with $p\ge1$, including the electrostatic MEMS
nonlinearity $(1-t)^{-2}$. The operator in \eqref{eq:main-model} is the
integral, or restricted, fractional Laplacian, with Fourier symbol
$|\xi|^{2s}$ and with zero values on the entire complement of $\Omega$.
It is not the spectral fractional power of the Dirichlet Laplacian.
We wish to determine in which dimensions stable solutions stay uniformly
away from $1$. We are particularly interested in the extremal solution,
obtained as the limit of the minimal solutions.

\subsection{The local MEMS problem and recent regularity results}

The corresponding local equation is
\begin{equation}\label{eq:local-model}
	-\Delta u=\lambda f(u)\quad\text{in }\Omega,
	\qquad u=0\quad\text{on }\partial\Omega.
\end{equation}
The parameter $\lambda$ represents the strength of the forcing. For the
classical electrostatic model, $u$ describes a normalized membrane deflection,
and $u=1$ represents touchdown. Mathematical treatments of this model,
including the minimal branch and the pull-in parameter, are developed in
\cite{EGG,LW}. The study of stable solutions and extremal parameters is
rooted in the work of Joseph--Lundgren \cite{JL}, Crandall--Rabinowitz
\cite{CR}, and Mignot--Puel \cite{MP}. Nedev's nonlinear testing method
\cite{Nedev} and its subsequent developments provide basic integral estimates
for extremal solutions.

For the singular power $f(t)=(1-t)^{-p}$, the local dimension threshold is
\begin{equation}\label{eq:local-power-threshold}
	N(p)=2+\frac{4p}{p+1}+4\sqrt{\frac p{p+1}}.
\end{equation}
Regularity holds below this threshold; radial singular examples demonstrate
its significance \cite{JL,MP,EGG}. For general singular nonlinearities,
Castorina--Esposito--Sciunzi \cite{CES} and Luo--Ye--Zhou \cite{LYZ}
obtained regularity results under structural or asymptotic assumptions on $f$.
Let us point out a difficulty peculiar to this problem. For nonlinearities
defined on the whole of $[0,\infty)$ one has the optimal regularity result
in dimensions up to nine for stable solutions \cite{CFROS}. When the
nonlinearity blows up at $1$, even a H\"older continuous function bounded
above by one may take the value one at an interior point.
   
Bruera--Cabr\'e \cite{BC} address precisely this issue. For the local MEMS
equation, their Theorem~1.1 proves an interior estimate for the primitive
$F(u)$ in dimensions $n\le6$ under the condition
\begin{equation}\label{eq:CR}
	\underline\gamma:=\liminf_{t\uparrow1}
	\frac{f(t)f''(t)}{f'(t)^2}>1.
\end{equation}
Here and below the quotient is understood on an interval ending at $1$
on which $f>0$ and $f'>0$; this eventual positivity is part of the CR
hypothesis. Equivalently, $f^{-\theta}$ is concave near one for some
$\theta>0$, with $f'>0$ there.
Their Theorem~1.3 gives the corresponding global estimate for nondecreasing
convex nonlinearities with zero Dirichlet data, as well as a low-dimensional
result without \eqref{eq:CR}. The divergence of $F$ then converts a finite
bound for $F(u)$ into strict separation from one. In the local theory the
uniform dimension-six range is optimal over the class of nonintegrable
singular nonlinearities.

Peng--Villegas \cite{PV} remove the CR assumption for radial solutions of
the local equation. They prove regularity in dimensions
$2\le n\le6$ under $f\ge0$ and $F(1)=\infty$, with a universal primitive
bound when $f$ is also nondecreasing. Their proof uses the radial ODE and
the identity
\begin{equation}\label{eq:local-radial-identity}
	\lambda F(u(0))
	=(n-1)\int_0^1\frac{u_r(r)^2}{r}\,dr+\frac12u_r(1)^2,
\end{equation}
together with stable radial derivative estimates of the type originating
in \cite{CC,Villegas}. Here we work with regular stable solutions and
their monotone limits. The estimates do not address arbitrary weak
solutions on a punctured ball.

\subsection{Fractional progress and the obstruction created by touchdown}

By a result of Caffarelli and Silvestre \cite{CS}, the integral fractional
Laplacian can be realized as the conormal derivative of a solution of a
local equation in one more variable, with weight $y^{1-2s}$. We refer to
\cite{CaSi} for regularity, maximum principles and Hamiltonian estimates
for this equation, to \cite{DPV} for the fractional Sobolev embeddings
and the underlying function spaces, and to \cite{ROSboundary} for
boundary regularity in the Dirichlet problem with zero exterior values.

For nonlinearities defined on $[0,\infty)$, Ros-Oton--Serra \cite{ROS}
develop the extremal-solution theory for the restricted operator and prove,
among other results, boundedness under general convexity when $n<4s$ and
under additional asymptotic structure in the range $n<10s$. Their nonlinear
Dirichlet-form inequalities and linear $L^p$ estimates are particularly useful
here. Capella--D\'avila--Dupaigne--Sire \cite{CDDS} treat a radial extremal
problem for the spectral fractional operator. For the integral operator,
Sanz-Perela \cite{SP} establishes radial weighted energy estimates and
boundedness for regular nonlinearities when
\begin{equation}\label{eq:regular-fractional-radial-range}
	n<2\bigl(s+2+\sqrt{2(s+1)}\bigr).
\end{equation}
These results concern boundedness of solutions whose nonlinearities are
defined beyond every finite value. Their boundedness conclusion alone is
insufficient for the singular problem \eqref{eq:main-model}.

Singular powers are included in Fazly's nonlocal system results \cite{Fazly}.
Specializing to the scalar MEMS equation gives, for $p>1$, the sufficient range
\begin{equation}\label{eq:known-power-fractional}
	n<2s+\frac{4s}{p+1}\left[p+\sqrt{p(p+1)}\right].
\end{equation}
The scalar specialization is obtained by taking equal parameters and equal
components in the MEMS system of \cite[Theorem 1.1, (1.16)]{Fazly}.
For general $f$, however, the quotient in \eqref{eq:CR} may oscillate
or tend to one. We are interested in estimates which do not require
a prescribed power behavior at the singular value.

More recently, Xiao~\cite{Xiao} proved a universal interior H\"older
estimate for stable solutions of fractional semilinear equations with
a nonnegative convex nonlinearity defined on the whole real line.
The condition on the dimension, expressed in terms of the best constant
in the fractional Hardy inequality, is optimal in the corresponding
class of finite-energy weak solutions. In particular, for the
half-Laplacian the estimate holds up to dimension eight.

Peng and Zou~\cite{PZ} studied the singular set of stable energy solutions,
allowing also nonlinearities which become singular at a finite value.
They gave a criterion for local regularity in terms of the concentration
of $f'(u)$ and obtained higher integrability estimates and bounds for
the Hausdorff dimension of the singular set. In the case of singular
powers their integrability criterion gives again
\eqref{eq:known-power-fractional}.

Let us see where the proofs for $-\Delta$ encounter difficulties when
one replaces it by $(-\Delta)^s$. In applying the operator to a convex
function of the solution, one obtains a chain inequality with a
nonnegative remainder. Moreover, to estimate $F(u)$ in an interior
ball one must take into account its values outside the ball. Finally,
even for radial solutions we no longer have the ordinary differential
equation which led to \eqref{eq:local-radial-identity}. In the extension
problem one must also estimate the contribution of the vertical derivative.

Our purpose here is to obtain a priori estimates for the distance of
the solution from the singular value. As we have seen, a uniform
H\"older estimate for $u$ alone does not suffice. Since the primitive
diverges at the finite endpoint, it suffices to bound $F(u)$.
Under a Crandall--Rabinowitz condition we obtain such an interior bound
without requiring the nonlinearity to be convex on its whole interval
of definition. For zero exterior values we also give global estimates
and apply them to the extremal solution.

Of particular interest is the following estimate in the radial case.
\[
\lambda F(\|u\|_{L^\infty(B_1)})
\le C_{n,s},
\qquad 2\le n\le6,\quad 0<s<1.
\]
It holds for every regular radially nonincreasing stable solution.
Here we assume neither convexity nor a Crandall--Rabinowitz condition
on $f$. Note that the dimensions are the same for all fractional orders,
although the constant may depend on $s$.

\subsection{Interior and global results under the CR condition}

A regular solution means a solution separated from the singular value on
the closed set under consideration, with the interior regularity required
to satisfy the fractional equation. All a priori estimates are first proved
for regular solutions, with constants independent of their individual
distance from $1$. For the zero-exterior problem, a regular solution in this paper is an
energy solution $u\in\widetilde H^s(\Omega)$ with
$0\le u\le1-\delta_u$ for some $\delta_u>0$. It is continuous on
$\mathbb R^n$ and has the interior regularity required by the equation.
For the interior problem, we require $u\in L^\infty(\mathbb R^n)$,
$u\in H^s_{\rm loc}(B_1)$, and separation on each compact subset of
$B_1$; the equation holds in distributions. These hypotheses suffice for
the local extension tests below. The word classical refers to the
fractional equation, and does not impose $C^2$ regularity when $f$ is only
$C^1$. No estimate below depends on $\delta_u$.
For a zero-exterior solution, stability is the inequality
\begin{equation}\label{eq:intro-stability}
	\lambda\int_\Omega f'(u)\xi^2\,dx
	\le\frac{c_{n,s}}2\iint_{\mathbb R^n\times\mathbb R^n}
	\frac{(\xi(x)-\xi(z))^2}{|x-z|^{n+2s}}\,dx\,dz
	\quad(\xi\in C_c^\infty(\Omega)).
\end{equation}
The same definition on compactly supported tests is used for interior
solutions with nonzero exterior values.

To prove our first result we follow the idea of \cite{BC} of estimating
the primitive. Let us indicate how we do this in the fractional case.
Taking $f(U)\eta$ in the stability inequality for the extension, we obtain
a weighted integral involving $ff''|\nabla U|^2$. By the CR condition
this gives an estimate for the gradient of a power of $f(U)$.
The concavity of $f^{-\theta}$ yields a dilation inequality which allows
us to estimate integrals in the extension in terms of integrals on its base.
The trace Sobolev inequality and an iteration on concentric balls then
give the integrability needed to bound $F(U)$ up to the base.

\begin{theorem}[Interior separation under the CR condition]
	\label{thm:interior}
	Let $0<s<1$, $0<\lambda_0\le\Lambda$, and let
	$f\in C^2([0,1))$ satisfy $f\ge0$, $f'\ge0$, $F(1)=\infty$, and
	\eqref{eq:CR}. Suppose
	\begin{equation}\label{eq:main-CR-dimension}
		n<2s\bigl(2+\sqrt{\underline\gamma}\bigr).
	\end{equation}
	If $u$ is a regular stable solution of $(-\Delta)^su=\lambda f(u)$
	in $B_1$, with $\lambda\in[\lambda_0,\Lambda]$ and $0\le u\le1$
	on all of $\mathbb R^n$, then
	\begin{equation}\label{eq:main-interior-bound}
		\|F(u)\|_{L^\infty(B_{1/2})}\le C,
		\qquad \|u\|_{L^\infty(B_{1/2})}\le1-\delta,
	\end{equation}
	where $C<\infty$ and $\delta>0$ depend only on $n,s,f,\lambda_0,\Lambda$.
	No prescribed exterior boundary value is required. In particular, $n\le6s$
	is sufficient under \eqref{eq:CR}.
\end{theorem}

For zero exterior values we may work directly with the Dirichlet form.
We take $f(u)^\sigma-f(0)^\sigma$ in the stability inequality and a
primitive of the square of its derivative as a function of the solution
in the equation. If $(\sigma-1)^2<\tau$ and $1<\tau<\underline\gamma$,
we obtain bounds for $\int f(u)^{2\sigma}f'(u)$ and for the fractional
energy of the first test function. We then use the inequality
\begin{equation}\label{eq:intro-primitive-chain}
	(-\Delta)^sF(u)\le\lambda f(u)^2
\end{equation}   
and the Green operator. The dimension condition is exactly
$n<2s(\sigma+1)$, which leads to \eqref{eq:main-CR-dimension}.
\begin{theorem}[Global and extremal regularity under the CR condition]
	\label{thm:global}
	Let $\Omega$ be a bounded $C^{1,1}$ domain, and let
	$f\in C^2([0,1))$ satisfy
	$f(0)>0$, $f'\ge0$, $f''\ge0$, $F(1)=\infty$, and \eqref{eq:CR}.
	Assume \eqref{eq:main-CR-dimension}.
	\begin{enumerate}
		\item For each finite $\Lambda>0$, every regular stable solution of
		\eqref{eq:main-model} with $0<\lambda\le\Lambda$ satisfies
		$\|F(u)\|_{L^\infty(\Omega)}\le C$ and $\|u\|_\infty\le1-\delta$,
		with constants independent of $u,\lambda$.
		\item The minimal branch has a finite positive extremal parameter
		$\lambda^*$, and its limit $u^*$ satisfies $\|u^*\|_\infty<1$.
		It solves the fractional equation classically in the interior, with the usual Dirichlet
		boundary regularity.
	\end{enumerate}
In particular, both conclusions hold whenever $n\le6s$.
\end{theorem}

Without \eqref{eq:CR}, convexity still gives
$\int_\Omega f(u)f'(u)\le C$. Section~\ref{sec:no-cr-low} combines
this estimate with \eqref{eq:intro-primitive-chain} to obtain global and
extremal separation on arbitrary bounded $C^{1,1}$ domains when $n<3s$.
This supplements the CR result and parallels the low-dimensional part of
\cite[Theorem 1.3]{BC}.

\subsection{Radial regularity without the CR condition}

In the absence of the CR condition the preceding absorption argument
is no longer available. For radial solutions we can use instead the term
$(n-1)U_r^2/r^2$ furnished by stability in the extension problem.
Proceeding as in \cite{CC,CDDS,SP}, we bound
$\int y^{1-2s}r^{-2\alpha}U_r^2$ for
$1\le\alpha<1+\sqrt{n-1}$. An explicit kernel computation then bounds
$\int\lambda f(u)|x|^{-\beta}$ when $2(\beta+s-\alpha)<n$ and
$0<\beta<n$. For $2\le n\le6$ we may choose
$\alpha>n/2$ and $\beta=n-s+\varepsilon$. Radial monotonicity yields
\[
\lambda f(u(r))\le Cr^{-s+\varepsilon},
\qquad u(0)-u(r)\le Cr^{s+\varepsilon}.
\]
To see why these two estimates suffice, integrate the first with respect to
$d[u(0)-u(r)]$ and integrate by parts. By the second estimate the power
to be integrated at the origin is $r^{2\varepsilon-1}$. This gives the
desired bound for the primitive. By differentiating tangentially in the
weak sense we need only assume that the nonlinearity is of class $C^1$,
without requiring it to be of class $C^2$.

\begin{theorem}[Radial separation without a CR condition]
	\label{thm:radial}
	Let $0<s<1$, $2\le n\le6$, and let $f\in C^1([0,1))$ be nonnegative
	and nondecreasing, with $F(1)=\infty$.
	\begin{enumerate}
		\item Every regular, radially nonincreasing stable solution of
		\eqref{eq:main-model} on $B_1$ satisfies
		\begin{equation}\label{eq:main-radial-bound}
			\lambda F(\|u\|_{L^\infty(B_1)})\le C_{n,s}.
		\end{equation}
		The constant is independent of $f$, $\lambda$, and $u$.
		\item If, in addition, $f(0)>0$ and $f$ is convex, the minimal extremal
		solution is radial and nonincreasing, and
		\begin{equation}\label{eq:main-radial-extremal}
			F(\|u^*\|_{L^\infty(B_1)})\le\frac{C_{n,s}}{\lambda^*}<\infty,
			\qquad\|u^*\|_{L^\infty(B_1)}<1.
		\end{equation}
	\end{enumerate}
	No assumption on $ff''/f'^2$, and no existence of such a quotient, is required.
\end{theorem}

\subsection{Consequences and comparison of the estimates}

Note that the range of dimensions in the radial case is independent of
$s$ and that the constant in \eqref{eq:main-radial-bound} is independent
of the nonlinearity. We use radial monotonicity twice, first to deduce
a pointwise estimate for the right-hand side from its weighted integral,
and then to ensure that $u(0)-u(r)$ is nondecreasing in $r$. The two
estimates thus give an integrable power at the origin. We do not claim
uniformity of the constant as $s$ approaches either endpoint.

For $f(t)=(1-t)^{-p}$ with $p\ge1$, we have
$\underline\gamma=1+1/p$. Thus \eqref{eq:main-CR-dimension} reads
$n<2s(2+\sqrt{1+1/p})$. For $p>1$ the specialized range
\eqref{eq:known-power-fractional} is larger. In the radial setting,
integration of the power and inversion of \eqref{eq:main-radial-bound}
give, with $C=C_{n,s}$,
\begin{align*}
	1-\|u\|_\infty&\ge e^{-C/\lambda} &&(p=1),\\
	1-\|u\|_\infty&\ge
	\left(1+(p-1)C/\lambda\right)^{-1/(p-1)} &&(p>1).
\end{align*}
In particular, the electrostatic nonlinearity gives a gap of at least
$\lambda/(\lambda+C)$.

The function $f(t)=\exp(1/(1-t))$ is positive, increasing and convex.
It satisfies $F(1)=\int_1^\infty e^z z^{-2}\,dz=\infty$, whereas
$ff''/(f')^2=1+2(1-t)\to1$. Hence Theorem~\ref{thm:radial} applies
even though \eqref{eq:CR} fails.

The distinction between a priori estimates and classification of weak
solutions is relevant here. We obtain the extremal bounds by passing
along the minimal branch. For classification and approximation results
in related fractional problems, see \cite{SPapprox}.

Section~\ref{sec:prelim} gives the analytic preliminaries.
Sections~\ref{sec:interior} and~\ref{sec:cr-global} establish the interior
and global estimates under \eqref{eq:CR}. Section~\ref{sec:no-cr-low}
proves Theorem~\ref{thm:no-cr} without symmetry, and
Section~\ref{sec:radial-no-cr} proves Theorem~\ref{thm:radial}.
Appendix~\ref{sec:branch} constructs the stable minimal branch.

\section{Preliminaries and analytic tools}\label{sec:prelim}

In this section we recall the extension theorem, the fractional Sobolev
embeddings, the estimates for the Green function and a weighted Sobolev
inequality. We give the normalizations and references that we shall use
throughout the paper. We also prove the comparison, composition and
reflection results, as well as the iteration estimate needed below.

\subsection{The restricted fractional Laplacian and its quadratic form}

In this section, $0<s<1$, $a=1-2s$, and
\begin{equation}\label{pre:normalizations}
	c_{n,s}=\frac{4^s s\Gamma(n/2+s)}{\pi^{n/2}\Gamma(1-s)},
	\qquad d_s=\frac{2^{2s-1}\Gamma(s)}{\Gamma(1-s)}.
\end{equation}
For a sufficiently regular function with an integrable tail, we use
\begin{equation}\label{pre:operator}
	(-\Delta)^s v(x)=c_{n,s}\,\operatorname{PV}
	\int_{\mathbb R^n}\frac{v(x)-v(z)}{|x-z|^{n+2s}}\,dz.
\end{equation}
The corresponding bilinear form is
\begin{equation}\label{pre:bilinear}
	\mathcal E_s(v,w)=\frac{c_{n,s}}2
	\int_{\mathbb R^n}\int_{\mathbb R^n}
	\frac{(v(x)-v(z))(w(x)-w(z))}{|x-z|^{n+2s}}\,dz\,dx.
\end{equation}
We write
\begin{equation}\label{pre:energyspace}
	\widetilde H^s(D)=
	\{v\in H^s(\mathbb R^n):v=0\text{ a.e. in }\mathbb R^n\setminus D\}.
\end{equation}
This definition, which includes the exterior condition, avoids the ambiguity of
the notation $H^s_0(D)$ at half-integer exponents.  For smooth compactly supported
functions, let $L_\varepsilon$ be the integral in \eqref{pre:operator}
restricted to $|x-z|>\varepsilon$. Symmetrizing before passing to the
limit gives
\begin{align}
	\int_{\mathbb R^n}w(-\Delta)^sv\,dx
	&=\lim_{\varepsilon\downarrow0}\int_{\mathbb R^n}wL_\varepsilon v\,dx\notag\\
	&=\lim_{\varepsilon\downarrow0}\frac{c_{n,s}}2
	\iint_{|x-z|>\varepsilon}
	\frac{(w(x)-w(z))(v(x)-v(z))}{|x-z|^{n+2s}}\,dz\,dx\notag\\
	&=\mathcal E_s(v,w).\label{pre:integrationparts}
\end{align}
The exchange of variables is legitimate at fixed $\varepsilon$.
After symmetrization the local radial majorant is $Cr^{1-2s}$,
which is integrable for every $s<1$.
The identity extends by density whenever its two sides are defined in the weak
sense.  Thus a weak solution of $(-\Delta)^s u=\lambda f(u)$ in $D$ satisfies
\begin{equation}\label{pre:weak}
	\mathcal E_s(u,\varphi)=\lambda\int_D f(u)\varphi\,dx
\end{equation}
for the admissible test functions.  Its stability condition is
\begin{equation}\label{pre:stability}
	\lambda\int_D f'(u)\xi^2\,dx\le\mathcal E_s(\xi,\xi)
	\qquad (\xi\in C_c^\infty(D)).
\end{equation}
For a regular solution with zero exterior values, the same inequality holds for
$\xi\in\widetilde H^s(D)$ by density and truncation.

\begin{lemma}
	\label{lem:pre-comparison}
	Let $D$ be bounded.  If $w\in\widetilde H^s(D)$ and
	$\mathcal E_s(w,\varphi)\le0$ for every nonnegative
	$\varphi\in\widetilde H^s(D)$, then $w\le0$ almost everywhere.  Consequently,
	ordered sources and ordered exterior values give ordered weak solutions.
	If $D\subset B_R$, then
	\begin{equation}\label{pre:poincare}
		\|w\|_{L^2(\mathbb R^n)}^2\le C(n,s)R^{2s}
		\mathcal E_s(w,w).
	\end{equation}
\end{lemma}
\begin{proof}
	For real numbers $A,B$, monotonicity and the $1$-Lipschitz property of
	$t\mapsto t_+$ imply
	\begin{equation}\label{pre:positivepart-pointwise}
		(A-B)(A_+-B_+)\ge |A_+-B_+|^2.
	\end{equation}
	Indeed, the two differences have the same sign and
	$|A_+-B_+|\le|A-B|$.  Testing with $w_+$ and integrating
	\eqref{pre:positivepart-pointwise} gives
	\[
	0\ge\mathcal E_s(w,w_+)\ge\mathcal E_s(w_+,w_+)\ge0.
	\]
	To conclude that $w_+=0$, and also to prove \eqref{pre:poincare}, note that
	$w(z)=0$ on the annulus $A_R=B_{3R}\setminus B_{2R}$ and
	$|x-z|\le4R$ for $x\in B_R$, $z\in A_R$.  The two symmetric cross terms in
	the double integral yield
	\begin{align*}
		\mathcal E_s(w,w)
		&\ge c_{n,s}\int_D|w(x)|^2
		\left(\int_{A_R}|x-z|^{-n-2s}\,dz\right)dx\\
		&\ge c_{n,s}(4R)^{-n-2s}|A_R|\int_D|w(x)|^2\,dx\\
		&=C_0(n,s)R^{-2s}\|w\|_{L^2(D)}^2.
	\end{align*}
	The assertion follows with $C=C_0^{-1}$.  The comparison assertion follows by
	applying the same positive-part test to the difference of the two functions;
	its positive part vanishes outside $D$ when their exterior data are ordered.
\end{proof}

\subsection{Extension, trace estimates, and stable tests}

For a bounded function $v$ on $\mathbb R^n$, its Caffarelli--Silvestre extension
is
\begin{equation}\label{pre:poisson}
	V(x,y)=P_s(\cdot,y)*v(x),\qquad
	P_s(x,y)=p_{n,s}\frac{y^{2s}}{(|x|^2+y^2)^{n/2+s}},\qquad
	p_{n,s}=\frac{\Gamma(n/2+s)}{\pi^{n/2}\Gamma(s)}.
\end{equation}
Clearly the kernel is nonnegative. To check that its integral is one,
we use polar coordinates and make the change of variables $t=r^2$. We obtain
\begin{align*}
	\int_{\mathbb R^n}(1+|x|^2)^{-n/2-s}\,dx
	&=\frac{|\mathbb S^{n-1}|}{2}
	\int_0^\infty t^{n/2-1}(1+t)^{-n/2-s}\,dt\\
	&=\frac{2\pi^{n/2}}{2\Gamma(n/2)}
	\frac{\Gamma(n/2)\Gamma(s)}{\Gamma(n/2+s)}
	=p_{n,s}^{-1}.
\end{align*}
Scaling $x=y\zeta$ therefore proves $\int P_s(x,y)\,dx=1$.
In particular, $0\le v\le1$ implies $0\le V\le1$.

The extension theorem \cite{CS}, with the constants in
\eqref{pre:normalizations}, states
\begin{equation}\label{pre:extensionpde}
	\operatorname{div}(y^a\nabla V)=0\quad\hbox{in }\mathbb R^{n+1}_+,
	\qquad V(x,0)=v(x),\qquad
	-d_s\lim_{y\downarrow0}y^aV_y=(-\Delta)^s v.
\end{equation}
The sign and the multiplicative constant can also be checked directly.  Since
the kernel has mass one,
\[
V(x,y)-v(x)=p_{n,s}y^{2s}
\int_{\mathbb R^n}
\frac{v(z)-v(x)}{(|x-z|^2+y^2)^{n/2+s}}\,dz.
\]
Differentiating this identity yields
\begin{align*}
	-y^aV_y(x,y)
	&=2sp_{n,s}\int_{\mathbb R^n}
	\frac{v(x)-v(z)}{(|x-z|^2+y^2)^{n/2+s}}\,dz\\
	&\quad -(n+2s)p_{n,s}y^2\int_{\mathbb R^n}
	\frac{v(x)-v(z)}{(|x-z|^2+y^2)^{n/2+s+1}}\,dz.
\end{align*}
For a smooth $v$, the second integral multiplied by $y^2$ tends to zero after
symmetrizing the numerator around $x$; the quadratic Taylor remainder near $x$
is integrable because $s<1$.  The first term tends to
$(2sp_{n,s}/c_{n,s})(-\Delta)^s v(x)$.  Finally,
\[
\frac{c_{n,s}}{2sp_{n,s}}
=\frac{4^s\Gamma(s)}{2\Gamma(1-s)}=d_s,
\]
which proves the normalization in \eqref{pre:extensionpde}.

For $v\in H^s(\mathbb R^n)$ the extension minimizes the weighted energy among
functions with trace $v$, and
\begin{equation}\label{pre:extensionenergy}
	\mathcal E_s(v,v)=d_s\int_{\mathbb R^{n+1}_+}y^a|\nabla V|^2\,dx\,dy
	\le d_s\int_{\mathbb R^{n+1}_+}y^a|\nabla\Psi|^2\,dx\,dy
\end{equation}
whenever $\Psi(x,0)=v(x)$.  To see the minimizing property once the weak
extension equation is known, write $\Psi=V+W$, where $W$ has zero trace.  Then
\[
\int y^a|\nabla\Psi|^2
=\int y^a|\nabla V|^2+2\int y^a\nabla V\cdot\nabla W
+\int y^a|\nabla W|^2
=\int y^a|\nabla V|^2+\int y^a|\nabla W|^2.
\]
The energy identity follows from integration by parts and
\eqref{pre:extensionpde}.  Approximation establishes it in the full energy
space.  Combining \eqref{pre:stability} and \eqref{pre:extensionenergy}, we
obtain the form of stability used below:
\begin{equation}\label{pre:extensionstability}
	\lambda\int_D f'(u)\Xi(x,0)^2\,dx
	\le d_s\int_{\mathbb R^{n+1}_+}y^a|\nabla\Xi|^2\,dx\,dy
\end{equation}
for every weighted energy test whose trace is compactly supported in $D$.

\begin{lemma}\label{lem:pre-tracesobolev}
	For $n>2s$, set $2_s^*=2n/(n-2s)$.  Then
	\begin{equation}\label{pre:tracesobolev}
		\|v\|_{L^{2_s^*}(\mathbb R^n)}^2
		\le S(n,s)\mathcal E_s(v,v)
		\le S(n,s)d_s\int_{\mathbb R^{n+1}_+}y^a|\nabla\Psi|^2
	\end{equation}
	for $v\in H^s(\mathbb R^n)$ and weighted energy competitors $\Psi$
	with trace $v$. In applications the trace is compactly supported.
	If $v\in\widetilde H^s(B_R)$ and $n=2s$, then for every $2\le q<\infty$,
	\begin{equation}\label{pre:criticaltrace}
		\|v\|_{L^q(B_R)}^2\le C(n,s,q)R^{2n/q}\mathcal E_s(v,v).
	\end{equation}
	If $n<2s$, then
	\begin{equation}\label{pre:supercriticaltrace}
		\|v\|_{L^\infty(B_R)}^2\le C(n,s)R^{2s-n}\mathcal E_s(v,v).
	\end{equation}
\end{lemma}
\begin{proof}
By the fractional Sobolev and Morrey inequalities (see \cite{DPV})
and \eqref{pre:extensionenergy}, we need only check the dependence on
the radius and dispose of the lower order term. On the unit ball the
critical and supercritical embeddings bound the norm on the left
	by the full $H^s(\mathbb R^n)$ norm.  Inequality \eqref{pre:poincare} absorbs
	the $L^2$ term for functions vanishing outside the unit ball.  For
	$v_R(\zeta)=v(R\zeta)$,
	\[
	\mathcal E_s(v_R,v_R)=R^{2s-n}\mathcal E_s(v,v),
	\qquad \|v_R\|_{L^q(B_1)}=R^{-n/q}\|v\|_{L^q(B_R)}.
	\]
	When $n=2s$, these identities yield the factor $R^{2n/q}$ in
	\eqref{pre:criticaltrace}; when $n<2s$, they yield $R^{2s-n}$ in
	\eqref{pre:supercriticaltrace}.  No $L^\infty$ embedding is asserted at
	$n=2s$.
\end{proof}

\subsection{Positive Green operators and separation from touchdown}

Let $G_D$ be the zero-exterior Green operator on a bounded $C^{1,1}$
domain $D$. For the linear estimates see \cite[Proposition 1.4]{ROS}.
We use the following kernel bounds, obtained by comparison with the
whole-space potential or the ball Green function \cite{Bucur}:
\begin{equation}\label{pre:greenbounds}
	0\le G_D(x,z)\le
	\begin{cases}
		C|x-z|^{2s-n},&n>2s,\\
		C\log\!\bigl(A/|x-z|\bigr),&n=2s,\\
		C,&n<2s.
	\end{cases}
\end{equation}
Here $A>\operatorname{diam}D$ is fixed sufficiently large, and all constants
may depend on $D,n,s$.  The last two cases occur only in dimension one.  They
follow from the explicit interval Green kernel; comparison with an enclosing
interval covers an arbitrary bounded domain in that dimension.  For $n>2s$,
the positive whole-space Riesz kernel bounds $G_D$ from above.

More explicitly, for an enclosing interval $(-L,L)$ the kernel is a
positive constant times
\[
|x-z|^{2s-1}\int_0^{b(x,z)}
t^{s-1}(1+t)^{-1/2}\,dt,\qquad
b(x,z)=\frac{(L^2-x^2)(L^2-z^2)}{L^2|x-z|^2}.
\]
For $s=1/2$ the integral is $O(1+\log(1+b))$, and for $s>1/2$
it is $O(1+b^{s-1/2})$. Since $b\le L^2/|x-z|^2$, these are the
claimed bounds. For $s=1/2$ the logarithmic majorant is uniformly
in $L^q(D)$ in either variable for every finite $q\ge1$, so
Minkowski's inequality also gives $G_D:L^1(D)\to L^q(D)$.
\begin{lemma}\label{lem:pre-green}
	If $p>n/(2s)$ and $p>1$, then
	\begin{equation}\label{pre:greenlinfinity}
		\|G_Dh\|_{L^\infty(D)}\le C(D,n,s,p)\|h\|_{L^p(D)}.
	\end{equation}
	When $n<2s$, the same conclusion holds with $p=1$.  The operator is
	positivity preserving.  If $v$ is an energy subsolution of
	$(-\Delta)^s v\le h$ in $D$ with $v\le0$ outside $D$, then
	\begin{equation}\label{pre:greensubsolution}
		v\le G_Dh\quad\hbox{in }D.
	\end{equation}
	For $n>2s$ and $1\le p<n/(2s)$, one also has
	\begin{equation}\label{pre:greensubcritical}
		\|G_Dh\|_{L^q(D)}\le C\|h\|_{L^p(D)}
		\quad\hbox{whenever}\quad
		\frac1q>\frac1p-\frac{2s}{n},\quad q\ge p.
	\end{equation}
\end{lemma}
\begin{proof}
	Positivity and comparison follow from Lemma~\ref{lem:pre-comparison}.  For
	$n>2s$ and $p>1$, let $p'=p/(p-1)$ and choose
	$R>\operatorname{diam}D$.  H\"older's inequality gives
	\begin{align*}
		|G_Dh(x)|
		&\le C\int_D|x-z|^{2s-n}|h(z)|\,dz\\
		&\le C\|h\|_{L^p(D)}
		\left(\int_{B_R}|z|^{-(n-2s)p'}\,dz\right)^{1/p'}\\
		&=C\|h\|_{L^p(D)}
		\left(|\mathbb S^{n-1}|
		\int_0^R r^{n-1-(n-2s)p'}\,dr\right)^{1/p'}.
	\end{align*}
	The last integral is finite precisely when
	\[
	n-(n-2s)p'>0
	\quad\Longleftrightarrow\quad
	n(p-1)>(n-2s)p
	\quad\Longleftrightarrow\quad 2sp>n.
	\]
	This proves \eqref{pre:greenlinfinity} in the first case.  If $n=2s$, the
	logarithmic kernel belongs to every finite $L^{p'}$ space on a bounded set:
	with $r=Ae^{-t}$,
	\[
	\int_0^R r^{n-1}\bigl(\log(A/r)\bigr)^{p'}\,dr
	=A^n\int_{\log(A/R)}^\infty e^{-nt}t^{p'}\,dt<\infty.
	\]
	H\"older's inequality therefore proves the assertion for every $p>1$.
	If $n<2s$, the bounded Green kernel gives directly
	$|G_Dh(x)|\le C\int_D|h|$.
	
	For \eqref{pre:greensubsolution}, the difference $w=v-G_Dh$ satisfies
	$(-\Delta)^s w\le0$ and has nonpositive exterior values.  Testing with $w_+$
	and using \eqref{pre:positivepart-pointwise} proves $w_+=0$.
	
	Finally, the truncated Riesz kernel
	$K(z)=|z|^{2s-n}\mathbf 1_{B_R}(z)$ belongs to $L^r$ for every
	$1\le r<n/(n-2s)$, since
	\[
	\int_{B_R}|K|^r
	=|\mathbb S^{n-1}|\int_0^R t^{n-1-(n-2s)r}\,dt<\infty.
	\]
	Young's convolution inequality, with
	$1+1/q=1/p+1/r$, gives \eqref{pre:greensubcritical}.  The strict inequality
	in that statement is exactly the condition $r<n/(n-2s)$.  We do not need the
	endpoint Hardy--Littlewood--Sobolev estimate in this paper.
\end{proof}

\subsection{Convex composition and its nonlocal remainder}

\begin{lemma}\label{lem:pre-chain}
	Let $\Phi\in C^1(I)$ be convex, and let $v$ take values in $I$. At every
	point where the expressions below are defined,
	\begin{equation}\label{pre:chain}
		(-\Delta)^s\Phi(v)
		=\Phi'(v)(-\Delta)^s v-\mathcal D_\Phi[v]
		\le\Phi'(v)(-\Delta)^s v,
	\end{equation}
	where the nonnegative remainder is
	\begin{equation}\label{pre:defect}
		\mathcal D_\Phi[v](x)=c_{n,s}\int_{\mathbb R^n}
		\frac{\Phi(v(z))-\Phi(v(x))-\Phi'(v(x))(v(z)-v(x))}
		{|x-z|^{n+2s}}\,dz\ge0.
	\end{equation}
	If, additionally, $\Phi\in C^2(I)$, for the $s$-harmonic extension $V$ one has
	\begin{equation}\label{pre:extensionchain}
		\operatorname{div}(y^a\nabla\Phi(V))
		=y^a\Phi''(V)|\nabla V|^2\ge0.
	\end{equation}
	If $(-\Delta)^s v=h$ on the boundary region under consideration, then
	\begin{equation}\label{pre:extensionchainflux}
		-d_s\lim_{y\downarrow0}y^a\partial_y\Phi(V)=\Phi'(v)h.
	\end{equation}
\end{lemma}
\begin{proof}
	For any $A,B\in I$, convexity gives
	$\Phi(B)-\Phi(A)-\Phi'(A)(B-A)\ge0$. When $\Phi\in C^2$, the
	fundamental theorem of calculus, applied twice, gives the more explicit formula
	\begin{align*}
		\Phi(B)-\Phi(A)-\Phi'(A)(B-A)
		&=(B-A)^2\int_0^1(1-t)\Phi''(A+t(B-A))\,dt\ge0.
	\end{align*}
	Rearranging this equality with $A=v(x)$ and $B=v(z)$, dividing by
	$|x-z|^{n+2s}$, and integrating first outside $B_\varepsilon(x)$ proves
	\eqref{pre:chain}--\eqref{pre:defect} after passage to the limit.  This is the
	nonlocal replacement for a local chain rule; the remainder cannot in general
	be omitted.  For the extension, ordinary differentiation gives
	\begin{align*}
		\operatorname{div}(y^a\nabla\Phi(V))
		&=\operatorname{div}(y^a\Phi'(V)\nabla V)\\
		&=\Phi'(V)\operatorname{div}(y^a\nabla V)
		+y^a\Phi''(V)|\nabla V|^2\\
		&=y^a\Phi''(V)|\nabla V|^2.
	\end{align*}
	Finally, $\partial_y\Phi(V)=\Phi'(V)V_y$ and
	\eqref{pre:extensionpde} give \eqref{pre:extensionchainflux}.  All identities
	can first be applied on compact subsets where $\Phi$ and its derivatives are
	bounded; truncation then gives their weak versions.  In particular, for
	$\Phi=F$, $F'=f$, and $f'\ge0$, the boundary source is $\lambda f(v)^2$.
	For merely $C^1$ convex functions we assert the nonlocal inequality in
	distributions; a pointwise integral identity requires that the integral
	defining the remainder converge. Use the supporting-line inequality
	in each truncated fractional integral. Passage to the limit in the weak
	sense gives the same nonlocal inequality; smooth convex approximation
	on the compact range of an individual regular solution gives an equivalent
	justification. The integral formulation of this convexity argument is also used in
	\cite[Section 4]{ROS}.
\end{proof}

\subsection{Reflection and a weighted local boundedness estimate}

We write $X=(x,y)\in\mathbb R^{n+1}$ and $w_a(X)=|y|^a$.  For a measurable
set $E$, set $\mu_a(E)=\int_Ew_a\,dX$.  Since $-1<a<1$, the weight $w_a$
belongs to the Muckenhoupt class $A_2$.  Indeed, on a ball separated from
$\{y=0\}$ by at least its radius, $w_a$ is comparable to a positive constant.
On a ball of radius $R$ whose center is within $2R$ of that hyperplane,
\[
\int_Bw_a\le CR^{n+1+a},\qquad
\int_Bw_a^{-1}\le CR^{n+1-a},
\]
and hence
\[
\left(\frac1{|B|}\int_Bw_a\right)
\left(\frac1{|B|}\int_Bw_a^{-1}\right)\le C(n,a).
\]

We use the following weighted Sobolev inequality of
Fabes--Kenig--Serapioni \cite{FKS}: there are $\chi>1$ and $C_S<\infty$,
depending only on $n,a$, such that, for a ball $\mathbb B_R$ centered on
$\{y=0\}$ and $\psi\in H^1_0(\mathbb B_R,w_a)$,
\begin{equation}\label{pre:fks-sobolev}
	\left(\frac1{\mu_a(\mathbb B_R)}
	\int_{\mathbb B_R}|\psi|^{2\chi}w_a\,dX\right)^{1/\chi}
	\le\frac{C_SR^2}{\mu_a(\mathbb B_R)}
	\int_{\mathbb B_R}|\nabla\psi|^2w_a\,dX.
\end{equation}
Only the existence of an exponent $\chi>1$ is used; we do not identify it with
the trace exponent $n/(n-2s)$.

\begin{lemma}\label{lem:pre-reflection}
	Let $Z$ belong locally to the weighted energy space in an upper half-ball.
	Assume, in the weak sense,
	\[
	\operatorname{div}(y^a\nabla Z)\ge0\quad(y>0),\qquad
	-\lim_{y\downarrow0}y^aZ_y\le0
	\]
	on its flat boundary.  Then the even reflection
	$\widehat Z(x,y)=Z(x,|y|)$ is a weighted subsolution:
	\begin{equation}\label{pre:reflectedweak}
		\int |y|^a\nabla\widehat Z\cdot\nabla\zeta\,dX\le0
		\qquad(0\le\zeta\in C_c^\infty).
	\end{equation}
	The positive part $\widehat Z_+$ has the same property.
\end{lemma}
\begin{proof}
	For a nonnegative test function $\zeta$, define on the upper half-ball
	$\zeta_e(x,y)=\zeta(x,y)+\zeta(x,-y)$.  A change of variables in the lower
	half-ball gives
	\[
	\int |y|^a\nabla\widehat Z\cdot\nabla\zeta
	=\int_{y>0}y^a\nabla Z\cdot\nabla\zeta_e.
	\]
	Integration by parts, or its weak formulation, shows that the last expression
	equals
	\[
	-\int_{y>0}\operatorname{div}(y^a\nabla Z)\zeta_e
	+\int_{y=0}\left(-\lim_{y\downarrow0}y^aZ_y\right)\zeta_e\le0.
	\]
	To pass to the positive part, let $\theta_\varepsilon$ be smooth convex
	nondecreasing approximations to $t_+$, with
	$0\le\theta_\varepsilon'\le1$.  Use
	$\theta_\varepsilon'(\widehat Z)\zeta$ in
	\eqref{pre:reflectedweak}.  This gives
	\begin{align*}
		\int |y|^a\nabla\theta_\varepsilon(\widehat Z)\cdot\nabla\zeta
		&\le-\int |y|^a\theta_\varepsilon''(\widehat Z)
		|\nabla\widehat Z|^2\zeta\le0.
	\end{align*}
	The chain rule for Lipschitz functions in the weighted energy space and
	dominated convergence yield the same inequality for $\widehat Z_+$.
\end{proof}

\begin{lemma}\label{lem:pre-moser}
	Let $W\ge0$ be a weak subsolution of
	$\operatorname{div}(|y|^a\nabla W)\ge0$ in $\mathbb B_R$, with
	$W\in H^1(\mathbb B_R,|y|^a)$.  Then, for $0<r<R$,
	\begin{equation}\label{pre:moser}
		\operatorname*{ess\,sup}_{\mathbb B_r}W
		\le C(n,s)\left(\frac{R}{R-r}\right)^{\kappa}
		\left(\frac1{\mu_a(\mathbb B_R)}
		\int_{\mathbb B_R}W^2|y|^a\,dX\right)^{1/2},
		\qquad \kappa=\frac{\chi}{\chi-1}.
	\end{equation}
\end{lemma}
\begin{proof}
Since we do not know yet that the subsolution is locally bounded,
we first truncate the powers occurring in the test function.
Fix $p\ge2$, $m>0$, and set, for $t\ge0$,
	\[
	h_m(t)=t\min\{t,m\}^{p-2},\qquad
	H_m(t)=\int_0^t\sqrt{h_m'(\tau)}\,d\tau.
	\]
	The function $h_m$ is Lipschitz, and
	\[
	h_m'(t)=
	\begin{cases}(p-1)t^{p-2},&0<t<m,\\m^{p-2},&t>m.\end{cases}
	\]
	At the point where the derivative changes, either representative may be used.
	For every $t\ge0$,
	\begin{equation}\label{pre:truncationbounds}
		\frac{h_m(t)^2}{h_m'(t)}\le t^p,
		\qquad H_m(t)^2
		\le t\int_0^th_m'(\tau)\,d\tau=t h_m(t)\le t^p,
	\end{equation}
	where the quotient at $t=0$ is taken to be zero.  The middle inequality is
	Cauchy--Schwarz.  Let $0\le\eta\le1$ be a compactly supported Lipschitz cutoff.
	Testing the subsolution inequality with $\eta^2h_m(W)$ gives
	\[
	\int\eta^2h_m'(W)|\nabla W|^2w_a
	\le2\int\eta h_m(W)|\nabla W||\nabla\eta|w_a.
	\]
	Apply $2AB\le\frac12A^2+2B^2$ with
	$A=\eta\sqrt{h_m'(W)}|\nabla W|$ and
	$B=h_m(W)|\nabla\eta|/\sqrt{h_m'(W)}$.  We obtain
	\begin{equation}\label{pre:moser-caccioppoli}
		\int\eta^2h_m'(W)|\nabla W|^2w_a
		\le4\int\frac{h_m(W)^2}{h_m'(W)}|\nabla\eta|^2w_a
		\le4\int W^p|\nabla\eta|^2w_a.
	\end{equation}
	Consequently,
	\begin{align*}
		\int|\nabla(\eta H_m(W))|^2w_a
		&\le2\int\eta^2|\nabla H_m(W)|^2w_a
		+2\int H_m(W)^2|\nabla\eta|^2w_a\\
		&\le10\int W^p|\nabla\eta|^2w_a.
	\end{align*}
	For every fixed finite $t$,
	$H_m(t)\to[2\sqrt{p-1}/p]t^{p/2}$ as $m\to\infty$.  Fatou's lemma in
	\eqref{pre:fks-sobolev}, together with the preceding energy bound, gives
	\begin{equation}\label{pre:moser-power}
		\left(\frac1{\mu_a(\mathbb B_R)}
		\int|\eta W^{p/2}|^{2\chi}w_a\right)^{1/\chi}
		\le \frac{Cp^2R^2}{\mu_a(\mathbb B_R)}
		\int W^p|\nabla\eta|^2w_a.
	\end{equation}
	The harmless replacement of $p^2/(p-1)$ by $p^2$ makes the constant uniform
	for all $p\ge2$.
	
	Now define
	\[
	R_j=r+(R-r)2^{-j},\qquad p_j=2\chi^j,\qquad j=0,1,2,\ldots.
	\]
	Choose $\eta_j=1$ in $\mathbb B_{R_{j+1}}$, supported in
	$\mathbb B_{R_j}$, and
	\[
	|\nabla\eta_j|\le\frac{2}{R_j-R_{j+1}}
	=\frac{2^{j+2}}{R-r}.
	\]
	Putting $p=p_j$ in \eqref{pre:moser-power} and taking the $p_j$-th root
	yields
	\begin{align*}
		\left(\frac1{\mu_a(\mathbb B_R)}
		\int_{\mathbb B_{R_{j+1}}}W^{p_{j+1}}w_a\right)^{1/p_{j+1}}
		&\le\left(Cp_j^2 4^{j+2}
		\frac{R^2}{(R-r)^2}\right)^{1/p_j}
		\left(\frac1{\mu_a(\mathbb B_R)}
		\int_{\mathbb B_{R_j}}W^{p_j}w_a\right)^{1/p_j}.
	\end{align*}
	The initial integral is finite because $W\in H^1(\mathbb B_R,w_a)$.
	This inequality both supplies the next integrability exponent and permits
	iteration.  The logarithm of the product of its constants is finite because
	\[
	\sum_{j=0}^\infty\frac1{p_j}
	=\frac{\chi}{2(\chi-1)},\qquad
	\sum_{j=0}^\infty\frac{j}{p_j}
	=\frac{\chi}{2(\chi-1)^2},\qquad
	\log p_j=\log2+j\log\chi.
	\]
	The power of $R/(R-r)$ in the product is therefore
	$2\sum_jp_j^{-1}=\chi/(\chi-1)=\kappa$.
	Letting $j\to\infty$ proves \eqref{pre:moser}.
\end{proof}

\begin{remark}\label{rem:pre-sourcecancellation}
	The preceding two lemmas are used after cancelling the thin-boundary source.
	For example, let $U$ extend a solution of $(-\Delta)^su=\lambda f(u)$,
	let $V=G_D(\lambda f(u)^2)$, and let $\widetilde V$ be its extension.  On a
	smaller cylinder whose base is contained in $D$, put
	$Z=F(U)-\widetilde V$.  Equations
	\eqref{pre:extensionchain}--\eqref{pre:extensionchainflux} give
	\[
	\operatorname{div}(y^a\nabla Z)=y^af'(U)|\nabla U|^2\ge0,
	\qquad -d_s\lim_{y\downarrow0}y^aZ_y
	=\lambda f(u)^2-\lambda f(u)^2=0.
	\]
	Thus $Z_+$ can be reflected and estimated by Lemma~\ref{lem:pre-moser}.
	Moreover, $V\ge0$ implies $\widetilde V\ge0$, so $Z_+\le F(U)$.
	This procedure uses only local values of $F(U)$ in the cylinder and does not
	require $F(u)$ to be finite on the entire exterior of the original equation.
\end{remark}

\section{Interior estimates under the Crandall--Rabinowitz condition}
\label{sec:interior}

In this section we prove Theorem~\ref{thm:interior}. Recall that the
exterior values need not vanish. We assume $0\le u\le1$ in $\mathbb R^n$
and require the equation and the stability inequality to hold in $B_1$.
All constants will be uniform for $\lambda_0\le\lambda\le\Lambda$,
with $\lambda_0>0$.

Let us first see why we may use the extension equation locally with
the exterior data of Theorem~\ref{thm:interior}. Given $K\Subset B_1$,
take a smooth cutoff
$\chi$ compactly supported in $B_1$ and equal to one near $K$.
The extension of $\chi u$ has finite energy by \eqref{pre:extensionenergy}.
For the extension $T$ of $(1-\chi)u$, separation of the supports and
differentiation of \eqref{pre:poisson} give on $K\times(0,1)$
\[
|T|+|\nabla_x T|\le C_K y^{2s},\qquad |T_y|\le C_K y^{2s-1}.
\]
In particular $y^{a_s}|T_y|^2\le C_K y^{2s-1}$ is integrable at zero.
Its conormal derivative on $K$ follows by dominated convergence in the
kernel formula. Adding the weak identities for the two extensions gives
the local equation with boundary source $\lambda f(u)$.
On each fixed compact cylinder over $K$, the Poisson kernel assigns
uniformly positive mass to a neighborhood of $K$ where $u$ is separated
from one. Thus $U$ is also separated there for the individual solution.
This justifies the local compositions below before any uniform estimates.
We write $a_s=1-2s$ and $U=P_{s,y}*u$.

\subsection{Two scalar consequences of the CR hypothesis}

The divergence of $F$ imposes an upper bound on the parameter in
\eqref{eq:CR}. Indeed, if $2<\tau<\underline\gamma$, then
$(f'/f^\tau)'\ge0$ near one. Hence $f'\ge c f^\tau$ on some
$[t_0,1)$, with $c>0$, and
\[
\int_{t_0}^1 f(t)\,dt\le c^{-1}\int_{f(t_0)}^\infty z^{1-\tau}\,dz<\infty,
\]
a contradiction. Thus $1<\underline\gamma\le2$ under \eqref{eq:CR}.

\begin{lemma}
	\label{lem:interior-dilation}
	Suppose that $f\in C^2([0,1))$, $f\ge0$, $f'\ge0$, $F(1)=\infty$, and
	$\underline\gamma>1$. For every fixed $m_0\in(0,1)$ there is $C<\infty$
	such that
	\begin{equation}\label{eq:interior-dilation}
		f\bigl(1-m(1-t)\bigr)\le C(1+f(t))
		\quad(0\le t<1,\ m_0\le m\le1).
	\end{equation}
	There is also a convex function $h$ on $[0,1)$ such that
	\begin{equation}\label{eq:bounded-convex-correction}
		f(t)\le h(t)\le f(t)+C\quad(0\le t<1).
	\end{equation}
\end{lemma}
\begin{proof}
	Choose $\theta>0$ with $1+\theta<\underline\gamma$. There is $t_0<1$
	such that $f>0$, $f'>0$, and $ff''\ge(1+\theta)f'^2$ on $[t_0,1)$.
	For $b=f^{-\theta}$, differentiation gives
	\begin{align*}
		b'&=-\theta f^{-\theta-1}f',\\
		b''&=\theta(\theta+1)f^{-\theta-2}f'^2
		-\theta f^{-\theta-1}f''\\
		&=-\theta f^{-\theta-2}\bigl(ff''-(1+\theta)f'^2\bigr)\le0.
	\end{align*}
	Since $f(t)\to\infty$, $b(1-)=0$. The graph of a differentiable concave
	function lies below its tangent line, so
	\[
	0=b(1-)\le b(t)+(1-t)b'(t)
	=f(t)^{-\theta}\left(1-\theta(1-t)\frac{f'(t)}{f(t)}\right).
	\]
	Consequently $f'/f\le[\theta(1-t)]^{-1}$ near $1$. If $t\ge t_0$,
	integration from $t$ to $1-m(1-t)$ gives
	\begin{align*}
		\log\frac{f(1-m(1-t))}{f(t)}
		&\le\frac1\theta\int_t^{1-m(1-t)}\frac{d\tau}{1-\tau}\\
		&=\frac1\theta\log\frac1m\le\frac1\theta\log\frac1{m_0}.
	\end{align*}
	Exponentiation proves \eqref{eq:interior-dilation} in this range.
	For $t<t_0$, its left-hand argument is at most
	$1-m_0(1-t_0)<1$, so the left-hand side is bounded independently of $t,m$.
	This proves the assertion on the remaining compact interval.
	
	The CR inequality implies $f''\ge0$ near $1$. Thus
	$M=\max\{0,\sup_{0\le t\le t_0}(-f''(t))\}<\infty$ after increasing
	$t_0$ if necessary. Set $h(t)=f(t)+Mt^2/2$. Then
	$h''=f''+M\ge0$, and $0\le h-f\le M/2$ on $[0,1)$.
\end{proof}

\begin{lemma}
	\label{lem:bulk-trace}
	Let $1/2\le r<R\le7/8$, $d=R-r$, and $q\ge1$. Then
	\begin{equation}\label{eq:bulk-trace}
		\int_0^{d/4}\int_{B_{(r+R)/2}}y^{a_s}f(U(x,y))^q\,dx\,dy
		\le C_qd^{2-2s}\left(1+\int_{B_R}f(u)^q\,dx\right).
	\end{equation}
\end{lemma}
\begin{proof}
	For $x\in B_{(r+R)/2}$ and $0<y<d/4$, put
	\[
	m=\int_{B_R}P_{s,y}(x-z)\,dz,
	\qquad v=\frac1m\int_{B_R}P_{s,y}(x-z)u(z)\,dz.
	\]
	The ball $B_{d/2}(x)$ is contained in $B_R$. The scaling of the Poisson
	kernel shows that
	\[
	m\ge\int_{B_{d/2}(x)}P_{s,y}(x-z)\,dz
	\ge\int_{B_2}P_{s,1}(z)\,dz=:m_0>0.
	\]
	Also $m\le1$ and $0\le v<1$. Because $u\le1$ outside $B_R$,
	\[
	U(x,y)\le mv+(1-m)=1-m(1-v).
	\]
	Monotonicity of $f$, Lemma~\ref{lem:interior-dilation}, and Jensen's
	inequality applied to the convex correction $h$ give
	\begin{align*}
		f(U)&\le C(1+f(v))\le C(1+h(v))\\
		&\le C\left(1+\frac1m\int_{B_R}P_{s,y}(x-z)h(u(z))\,dz\right)\\
		&\le C\left(1+\frac1m\int_{B_R}P_{s,y}(x-z)f(u(z))\,dz\right).
	\end{align*}
	The measure $m^{-1}P_{s,y}(x-z)\,dz$ on $B_R$ has total mass one.
	Applying Jensen again, now to $t\mapsto t^q$, yields
	\[
	f(U)^q\le C_q\left(1+\frac1m
	\int_{B_R}P_{s,y}(x-z)f(u(z))^q\,dz\right).
	\]
	Integrate in $x$, use $m\ge m_0$, and then use
	$\int_{\mathbb R^n}P_{s,y}(x-z)\,dx=1$. The result is
	\[
	\int_{B_{(r+R)/2}}f(U)^q\,dx
	\le C_q\left(1+\int_{B_R}f(u)^q\,dx\right).
	\]
	Finally,
	$\int_0^{d/4}y^{a_s}\,dy=(d/4)^{2-2s}/(2-2s)$,
	which proves \eqref{eq:bulk-trace}.
\end{proof}

\subsection{Local mass, energy, and the stability calculation}

\begin{lemma}
	\label{lem:interior-base}
	There are constants independent of the individual solution such that
	\begin{equation}\label{eq:interior-base}
		\int_{B_{15/16}}f(u)\,dx\le C,
		\qquad
		\int_{B_{7/8}\times(0,1)}y^{a_s}|\nabla U|^2\,dx\,dy\le C.
	\end{equation}
	The same energy bound holds with any fixed slightly larger inner ball
	in place of $B_{7/8}$.
\end{lemma}
\begin{proof}
	Choose $\varphi\in C_c^\infty(B_1)$, $0\le\varphi\le1$, equal to one
	on $B_{15/16}$. The distributional equation and $0\le u\le1$ imply
	\begin{align*}
		\lambda_0\int_{B_{15/16}}f(u)\,dx
		&\le\lambda\int_{B_1}f(u)\varphi\,dx\\
		&=\int_{\mathbb R^n}u(-\Delta)^s\varphi\,dx\\
		&\le\int_{\mathbb R^n}\bigl(( -\Delta)^s\varphi\bigr)_+\,dx<\infty.
	\end{align*}
	The last integral is finite because $(-\Delta)^s\varphi$ is bounded
	locally and is $O(|x|^{-n-2s})$ at infinity.
	
	Take a cutoff $\Psi$ supported in $B_{15/16}\times[0,2)$ and equal to
	one on $B_{7/8}\times[0,1]$. Test the weak extension equation with
	$U\Psi^2$:
	\[
	d_s\int y^{a_s}|\nabla U|^2\Psi^2
	+2d_s\int y^{a_s}U\Psi\nabla U\cdot\nabla\Psi
	=\lambda\int_{B_1}f(u)u\Psi(x,0)^2\,dx.
	\]
	Using $2AB\le A^2/2+2B^2$ and $0\le U\le1$, we obtain
	\[
	\frac{d_s}2\int y^{a_s}|\nabla U|^2\Psi^2
	\le\Lambda\int_{B_{15/16}}f(u)\,dx
	+2d_s\int y^{a_s}|\nabla\Psi|^2.
	\]
	This proves the claimed energy bound. Moving the fixed cutoffs slightly
	outward proves its final variant.
\end{proof}

\begin{lemma}[Interior nonlinear Caccioppoli estimate]
	\label{lem:interior-caccioppoli}
	Fix
	\begin{equation}\label{eq:interior-exponents}
		1<\tau<\underline\gamma,
		\qquad 2<\sigma<1+\sqrt\tau.
	\end{equation}
	For cutoffs $0\le\zeta\le1$ supported in a fixed inner extension cylinder,
	\begin{equation}\label{eq:interior-caccioppoli}
		\int y^{a_s}\left|\nabla(f(U)^\sigma)\right|^2\zeta^2
		\le C\int y^{a_s}f(U)^{2\sigma}|\nabla\zeta|^2+C.
	\end{equation}
\end{lemma}
\begin{proof}
	Set $c=f(U)$. The extension equation gives
	\[
	\operatorname{div}(y^{a_s}\nabla c)
	=y^{a_s}f''(U)|\nabla U|^2,
	\qquad
	-d_s\lim_{y\downarrow0}y^{a_s}c_y=\lambda f'(u)f(u).
	\]
	For a compactly supported $\eta$, expand the square and integrate by parts:
	\begin{align*}
		\int y^{a_s}|\nabla(c\eta)|^2
		&=\int y^{a_s}c^2|\nabla\eta|^2
		+\int y^{a_s}\nabla c\cdot\nabla(c\eta^2)\\
		&=\int y^{a_s}f(U)^2|\nabla\eta|^2
		-\int y^{a_s}f(U)f''(U)|\nabla U|^2\eta^2\\
		&\qquad+\frac\lambda{d_s}\int_{B_1}f'(u)f(u)^2\eta(x,0)^2\,dx.
	\end{align*}
	Apply extension stability to $c\eta$ and cancel the identical trace term.
	We find
	\begin{equation}\label{eq:local-basic-stability}
		\int y^{a_s}f(U)f''(U)|\nabla U|^2\eta^2
		\le\int y^{a_s}f(U)^2|\nabla\eta|^2.
	\end{equation}
	There are $t_0<1$ and $K<\infty$ such that
	\[
	ff''\ge\tau f'^2-K\mathbf1_{[0,t_0]}.
	\]
	Use $\eta=f(U)^{\sigma-1}\zeta$ in
	\eqref{eq:local-basic-stability}. If
	\[
	I=\int y^{a_s}f(U)^{2\sigma-2}f'(U)^2|\nabla U|^2\zeta^2,
	\qquad J=\int y^{a_s}f(U)^{2\sigma}|\nabla\zeta|^2,
	\]
	the result after expansion is
	\[
	\tau I\le(\sigma-1)^2I
	+2(\sigma-1)\int y^{a_s}f(U)^{2\sigma-1}f'(U)
	\zeta\nabla U\cdot\nabla\zeta+J+C.
	\]
	The final constant is finite by Lemma~\ref{lem:interior-base}, since
	$f(U)^{2\sigma-2}$ is bounded on $\{U\le t_0\}$.
	For every $\delta>0$, Cauchy--Schwarz and Young's inequality bound the
	absolute value of the cross term by $\delta I+C_\delta J$.
	Choose $0<\delta<\tau-(\sigma-1)^2$. Then
	\[
	\bigl(\tau-(\sigma-1)^2-\delta\bigr)I\le C_\delta J+C.
	\]
	Since $|\nabla(f(U)^\sigma)|^2=\sigma^2f(U)^{2\sigma-2}f'(U)^2
	|\nabla U|^2$, this is the desired estimate.
	If $f$ vanishes at an initial value, the choice $\sigma>2$ makes every
	power used here continuously differentiable; smooth approximation of the
	test functions gives the same calculation.
\end{proof}

\subsection{Trace integrability and the iteration on nested balls}

\begin{proposition}\label{prop:interior-Lp}
	For $n>2s$, set $p=2\sigma n/(n-2s)$ with $\sigma$ as in
	\eqref{eq:interior-exponents}. Then
	\begin{equation}\label{eq:interior-Lp}
		\|f(u)\|_{L^p(B_{3/4})}\le C.
	\end{equation}
	For $n\le2s$, the same conclusion holds for every prescribed finite $p$.
\end{proposition}
\begin{proof}
	Let $3/4\le r<R\le7/8$ and $d=R-r$. Choose $\zeta$ equal to one on
	$B_r\times[0,d/8]$, supported in $B_{(r+R)/2}\times[0,d/4)$, and
	with $|\nabla\zeta|\le C/d$. Apply the trace Sobolev inequality to
	$f(U)^\sigma\zeta$. Lemmas~\ref{lem:interior-caccioppoli} and
	\ref{lem:bulk-trace} give
	\begin{align}
		\|f(u)\|_{L^p(B_r)}^{2\sigma}
		&\le C\int y^{a_s}|\nabla(f(U)^\sigma\zeta)|^2\nonumber\\
		&\le Cd^{-2}\int_0^{d/4}\int_{B_{(r+R)/2}}
		y^{a_s}f(U)^{2\sigma}\,dx\,dy+C\nonumber\\
		&\le Cd^{-2s}\left(1+\|f(u)\|_{L^{2\sigma}(B_R)}^{2\sigma}\right).
		\label{eq:interior-iteration-start}
	\end{align}
	If $n\le2s$, choose any $p>2\sigma$ and use the corresponding finite
	trace embedding for functions supported in $B_1$. The fractional
	Poincar\'e inequality controls the inhomogeneous trace $L^2$ term by
	the energy, and the minimizing extension bounds that energy by the
	displayed bulk energy. Thus
	\eqref{eq:interior-iteration-start} still holds, with a possibly larger
	constant depending on $p$.
	
	Define
	\[
	\vartheta=\frac{p-2\sigma}{2\sigma(p-1)}\in(0,1),
	\qquad \frac1{2\sigma}=\vartheta+\frac{1-\vartheta}{p}.
	\]
	H\"older interpolation and the local $L^1$ bound yield
	\[
	\|f(u)\|_{L^{2\sigma}(B_R)}^{2\sigma}
	\le\|f(u)\|_{L^1(B_R)}^{2\sigma\vartheta}
	\|f(u)\|_{L^p(B_R)}^{2\sigma(1-\vartheta)}
	\le C\|f(u)\|_{L^p(B_R)}^{2\sigma(1-\vartheta)}.
	\]
	Put $H(r)=\|f(u)\|_{L^p(B_r)}^{2\sigma}$. Applying Young's inequality
	with conjugate exponents $1/(1-\vartheta)$ and $1/\vartheta$ in
	\eqref{eq:interior-iteration-start} gives, for each $\eta\in(0,1)$,
	\begin{equation}\label{eq:interior-hole-fill}
		H(r)\le\eta H(R)+C_\eta(R-r)^{-A},
		\qquad A=2s/\vartheta.
	\end{equation}
	Here we enlarged $C_\eta$ to include the term $Cd^{-2s}$.
	
To iterate this inequality, let
	$r_j=3/4+(1/8)(1-2^{-j})$. Then
	$r_{j+1}-r_j=2^{-j-4}$. Repeatedly applying
	\eqref{eq:interior-hole-fill} gives
	\[
	H(3/4)\le\eta^k H(r_k)
	+C_\eta2^{4A}\sum_{j=0}^{k-1}(\eta2^A)^j.
	\]
	Choose $\eta<2^{-A}$. For the individual regular solution,
	$H(r_k)\le H(7/8)<\infty$. Therefore the first term tends to zero as
	$k\to\infty$, while the geometric series is bounded. Its bound is
	independent of the solution. This proves \eqref{eq:interior-Lp}.
\end{proof}

\subsection{Control of the primitive and proof of Theorem~\ref{thm:interior}}

By the strict inequality on the dimension in Theorem~\ref{thm:interior},
we may choose $\tau$ and $\sigma$ in \eqref{eq:interior-exponents} so that
\[
n<2s(\sigma+1).
\]
Indeed, the supremum of $\sigma+1$ over these choices is
$2+\sqrt{\underline\gamma}$. For $n>2s$, the exponent from
Proposition~\ref{prop:interior-Lp} then satisfies
\[
\frac p2=\frac{\sigma n}{n-2s}>\frac n{2s},
\]
because multiplication by the positive denominator gives
$2s\sigma>n-2s$. If $n\le2s$, choose any finite
$p>\max\{2\sigma,n/s,2\}$.

Let $V$ solve
\[
(-\Delta)^sV=\lambda f(u)^2\quad\hbox{in }B_{3/4},
\qquad V=0\quad\hbox{in }\mathbb R^n\setminus B_{3/4}.
\]
The Green estimate and Proposition~\ref{prop:interior-Lp} show that
\begin{equation}\label{eq:local-potential-bound}
	0\le V\le C\Lambda\|f(u)^2\|_{L^{p/2}(B_{3/4})}\le C.
\end{equation}
Let $\mathcal V=P_{s,y}*V$, and define $Z=F(U)-\mathcal V$.
In a fixed cylinder above $B_{5/8}$,
\begin{align*}
	\operatorname{div}(y^{a_s}\nabla Z)
	&=y^{a_s}f'(U)|\nabla U|^2\ge0,\\
	-d_s\lim_{y\downarrow0}y^{a_s}Z_y
	&=\lambda f(u)^2-(-\Delta)^sV=0.
\end{align*}
Thus the even reflection of $Z_+$ across $y=0$ is a weak subsolution
for $\operatorname{div}(|y|^{a_s}\nabla\cdot)$. Apply the weighted local
boundedness lemma from Section~\ref{sec:prelim} in finitely many fixed
balls covering $\overline B_{1/2}\times\{0\}$. It gives
\[
\sup_{B_{1/2}}Z_+(x,0)
\le C\left(\int_0^{1/32}\int_{B_{5/8}}
y^{a_s}Z_+^2\,dx\,dy\right)^{1/2}.
\]
Since $\mathcal V\ge0$ and $F(t)\le tf(t)\le f(t)$ for $0\le t<1$,
\[
Z_+\le F(U)\le f(U).
\]
Lemma~\ref{lem:bulk-trace}, on fixed nested balls, bounds the last
weighted $L^2$ norm by $C(1+\|f(u)\|_{L^2(B_{3/4})})\le C$.
Combining this with \eqref{eq:local-potential-bound} yields
\[
F(u(x))=Z(x,0)+V(x)\le C\qquad(x\in B_{1/2}).
\]
The passage from the essential upper bound in the extension to its trace
uses continuity for each regular solution; the bound itself is uniform.
Because $F(1-)=\infty$, this is equivalent to a uniform strict gap from
$1$. If $f$ initially vanishes, use the upper generalized inverse of
$F$; its value at any finite argument is still strictly smaller than $1$.
This completes the proof of Theorem~\ref{thm:interior}.

\begin{remark}[What the interior statement does and does not assert]
Note that the exterior values enter our estimate only through the
natural assumption $0\le u\le1$. The bound depends on $f,n,s,\lambda_0,\Lambda$.
We do not obtain here the precise dependence $C\|u\|_{L^1(B_1)}^2$
of the local result of Bruera and Cabr\'e. Note also why no estimate
on the tail of $F(u)$ is needed. We estimate $F(U)$ in the extension
and apply Lemma~\ref{lem:bulk-trace} before restricting to the base.
\end{remark}

\section{Global estimates under the Crandall--Rabinowitz condition}
\label{sec:cr-global}

We turn now to the case of zero exterior values. Here we shall obtain
estimates uniform for $0<\lambda\leq\Lambda$, with $\Lambda<\infty$
fixed. Recall that the bilinear form is given by
\begin{equation}\label{eq:cr-form}
	\mathcal E_s(v,w)
	=\frac{c_{n,s}}2\iint_{\mathbb R^n\times\mathbb R^n}
	\frac{(v(x)-v(y))(w(x)-w(y))}{|x-y|^{n+2s}}\,dx\,dy.
\end{equation}
Thus the weak equation and stability inequality read
\begin{align}
	\mathcal E_s(u,\varphi)&=\lambda\int_\Omega f(u)\varphi\,dx,
	\label{eq:cr-weak}\\
	\lambda\int_\Omega f'(u)\xi^2\,dx&\leq\mathcal E_s(\xi,\xi).
	\label{eq:cr-stability}
\end{align}
For an individual classical solution, all compositions used below are Lipschitz on the compact interval $[0,\|u\|_\infty]$. Their use as energy test functions is therefore legitimate. Although these Lipschitz constants can depend on the individual solution, the estimates proved below do not.

\begin{lemma}\label{lem:cr-nonlinear-test}
	Let $g\in C^1([0,1))$ satisfy $g(0)=0$, and define
	\begin{equation}\label{eq:cr-G-definition}
		G(t)=\int_0^t g'(r)^2\,dr.
	\end{equation}
	Then every classical stable solution satisfies
	\begin{align}
		\mathcal E_s(g(u),g(u))
		&\leq\lambda\int_\Omega f(u)G(u)\,dx,
		\label{eq:cr-composition-energy}\\
		\int_\Omega\bigl[f'(u)g(u)^2-f(u)G(u)\bigr]\,dx&\leq0.
		\label{eq:cr-master-test}
	\end{align}
\end{lemma}
\begin{proof}
	For $a\geq b$, the fundamental theorem of calculus and Cauchy--Schwarz give
	\begin{align*}
		(g(a)-g(b))^2
		&=\left(\int_b^a g'(r)\,dr\right)^2\\
		&\leq\left(\int_b^a1\,dr\right)
		\left(\int_b^a g'(r)^2\,dr\right)\\
		&=(a-b)(G(a)-G(b)).
	\end{align*}
	Interchanging $a$ and $b$ shows that the same inequality holds for every pair $a,b\in[0,1)$. Apply it with $a=u(x)$ and $b=u(y)$, multiply by $c_{n,s}/(2|x-y|^{n+2s})$, and integrate over $\mathbb R^n\times\mathbb R^n$. Since $u=0$ outside $\Omega$ and $g(0)=G(0)=0$, both compositions have zero exterior values. We obtain
	\begin{align*}
		\mathcal E_s(g(u),g(u))
		&\leq\mathcal E_s(u,G(u))\\
		&=\lambda\int_\Omega f(u)G(u)\,dx,
	\end{align*}
	where the last equality is \eqref{eq:cr-weak} with $\varphi=G(u)$. Taking $\xi=g(u)$ in \eqref{eq:cr-stability} yields
	\[
	\lambda\int_\Omega f'(u)g(u)^2\,dx
	\leq\mathcal E_s(g(u),g(u))
	\leq\lambda\int_\Omega f(u)G(u)\,dx.
	\]
	Division by $\lambda>0$ proves \eqref{eq:cr-master-test}.
\end{proof}

\begin{lemma}
	\label{lem:cr-coercivity}
	Assume $f(0)>0$, $f'\geq0$, $f''\geq0$, $f(t)\to+\infty$ as $t\uparrow1$, and
	\[
	\underline\gamma=\liminf_{t\uparrow1}
	\frac{f(t)f''(t)}{f'(t)^2}>1.
	\]
	Fix
	\begin{equation}\label{eq:cr-parameters}
		1<\tau<\underline\gamma,
		\qquad 1<a<1+\sqrt\tau,
		\qquad k=\frac{a^2}{2a-1+\tau}<1.
	\end{equation}
	Put
	\begin{equation}\label{eq:cr-power-tests}
		g_a(t)=f(t)^a-f(0)^a,
		\qquad
		G_a(t)=a^2\int_0^t f(r)^{2a-2}f'(r)^2\,dr.
	\end{equation}
	There exist constants $C_0,C_1<\infty$, depending only on $f,\tau,a$, such that
	\begin{align}
		G_a(t)&\leq kf(t)^{2a-1}f'(t)+C_0,
		\label{eq:cr-G-upper}\\
		f'(t)g_a(t)^2-f(t)G_a(t)
		&\geq\frac{1-k}{2}f(t)^{2a}f'(t)-C_1
		\label{eq:cr-coercive}
	\end{align}
	for every $0\leq t<1$.
\end{lemma}
\begin{proof}
	The inequality $k<1$ follows directly from
	\[
	2a-1+\tau-a^2=\tau-(a-1)^2>0.
	\]
	By the definition of $\underline\gamma$, there is $t_0<1$ such that
	\[
	f(t)f''(t)\geq\tau f'(t)^2
	\quad\text{for }t_0\leq t<1.
	\]
Differentiating, we obtain
	\begin{align*}
		\frac{d}{dt}\bigl(f^{2a-1}f'\bigr)
		&=(2a-1)f^{2a-2}f'^2+f^{2a-1}f''\\
		&\geq(2a-1)f^{2a-2}f'^2
		+\tau f^{2a-2}f'^2\\
		&=(2a-1+\tau)f^{2a-2}f'^2.
	\end{align*}
	Consequently, for $t\geq t_0$,
	\begin{align*}
		G_a(t)
		&=G_a(t_0)+a^2\int_{t_0}^t f^{2a-2}f'^2\,dr\\
		&\leq G_a(t_0)
		+k\bigl[f(t)^{2a-1}f'(t)-f(t_0)^{2a-1}f'(t_0)\bigr].
	\end{align*}
	Enlarging a nonnegative constant on the compact interval $[0,t_0]$ proves \eqref{eq:cr-G-upper} globally.
	
	Convexity and blow-up of $f$ imply $f'(t)\to+\infty$. Indeed, if the nondecreasing function $f'$ were bounded by $M$, then
	\[
	f(t)=f(0)+\int_0^t f'(r)\,dr\leq f(0)+M,
	\]
	contradicting $f(t)\to+\infty$. It follows that
	\begin{align*}
		\frac{g_a(t)^2}{f(t)^{2a}}
		&=\left(1-\frac{f(0)^a}{f(t)^a}\right)^2\longrightarrow1,\\
		\frac{C_0f(t)}{f(t)^{2a}f'(t)}
		&=\frac{C_0}{f(t)^{2a-1}f'(t)}\longrightarrow0.
	\end{align*}
	Let $d=(1-k)/4$. Choose $t_1<1$ so close to $1$ that, for $t\geq t_1$,
	\[
	g_a(t)^2\geq(1-d)f(t)^{2a},
	\qquad
	C_0f(t)\leq d f(t)^{2a}f'(t).
	\]
	Using \eqref{eq:cr-G-upper}, we then obtain
	\begin{align*}
		f'g_a^2-fG_a
		&\geq(1-d)f^{2a}f'-kf^{2a}f'-C_0f\\
		&\geq(1-d-k-d)f^{2a}f'\\
		&=\frac{1-k}{2}f^{2a}f'.
	\end{align*}
	On $[0,t_1]$ all terms are continuous and bounded. Subtracting a sufficiently large constant $C_1$ extends this inequality to the full interval $[0,1)$.
\end{proof}

\begin{proposition}
	\label{prop:cr-energy}
	Under the hypotheses and parameter choices of Lemma~\ref{lem:cr-coercivity}, there is a constant $C$ independent of the classical stable solution and of $0<\lambda\leq\Lambda$ such that
	\begin{equation}\label{eq:cr-energy-final}
		\int_\Omega f(u)^{2a}f'(u)\,dx
		+\int_\Omega f(u)\,dx
		+\mathcal E_s(g_a(u),g_a(u))\leq C.
	\end{equation}
	If $n>2s$, this implies
	\begin{equation}\label{eq:cr-Lq}
		\|f(u)\|_{L^{q_a}(\Omega)}\leq C,
		\qquad q_a=\frac{2an}{n-2s}.
	\end{equation}
	If $n=2s$, the same conclusion holds for every fixed finite exponent $q_a$. If $n<2s$, $f(u)$ is uniformly bounded.
\end{proposition}
\begin{proof}
	Apply \eqref{eq:cr-master-test} to $g_a$, and then use \eqref{eq:cr-coercive}:
	\begin{align*}
		0
		&\geq\int_\Omega\bigl[f'(u)g_a(u)^2-f(u)G_a(u)\bigr]\,dx\\
		&\geq\frac{1-k}{2}\int_\Omega f(u)^{2a}f'(u)\,dx-C_1|\Omega|.
	\end{align*}
	Thus
	\begin{equation}\label{eq:cr-weighted-L1}
		\int_\Omega f(u)^{2a}f'(u)\,dx
		\leq\frac{2C_1|\Omega|}{1-k}=:C_2.
	\end{equation}
	Because $f^{2a-1}f'\to+\infty$, there is a constant $C_3$ such that
	\[
	f(t)\leq C_3\bigl(1+f(t)^{2a}f'(t)\bigr)
	\quad(0\leq t<1).
	\]
	Integrating and invoking \eqref{eq:cr-weighted-L1} gives
	\begin{equation}\label{eq:cr-f-L1}
		\int_\Omega f(u)\,dx\leq C_3(|\Omega|+C_2)=:C_4.
	\end{equation}
	Next, \eqref{eq:cr-composition-energy} and \eqref{eq:cr-G-upper} give
	\begin{align*}
		\mathcal E_s(g_a(u),g_a(u))
		&\leq\lambda\int_\Omega f(u)G_a(u)\,dx\\
		&\leq\lambda k\int_\Omega f(u)^{2a}f'(u)\,dx
		+\lambda C_0\int_\Omega f(u)\,dx\\
		&\leq\Lambda(kC_2+C_0C_4).
	\end{align*}
This proves \eqref{eq:cr-energy-final}. Note that $\lambda$ cancels
in the first estimate. It is for this reason that we need no positive
lower bound on $\lambda$.
	
	For $n>2s$, set $2_s^*=2n/(n-2s)$. The fractional Sobolev inequality and the preceding energy bound show that
	\[
	\|g_a(u)\|_{L^{2_s^*}(\Omega)}^2
	\leq S_{n,s}\mathcal E_s(g_a(u),g_a(u))\leq C.
	\]
	Since $f(u)^a=g_a(u)+f(0)^a$, the triangle inequality yields
	\begin{align*}
		\|f(u)\|_{L^{a2_s^*}(\Omega)}^a
		&=\|f(u)^a\|_{L^{2_s^*}(\Omega)}\\
		&\leq\|g_a(u)\|_{L^{2_s^*}(\Omega)}
		+f(0)^a|\Omega|^{1/2_s^*}\leq C.
	\end{align*}
	Taking the $a$th root proves \eqref{eq:cr-Lq}. At $n=2s$, use the embedding into every finite $L^r$. At $n<2s$, use the embedding into $L^\infty$.
\end{proof}

\subsection{The primitive bound and proof of Theorem~\ref{thm:global}}

The pointwise convexity inequality for $F$ is
\begin{equation}\label{eq:cr-convex-F}
	F(b)\geq F(a)+f(a)(b-a)
	\quad(a,b\in[0,1)).
\end{equation}
Rearranging gives $F(a)-F(b)\leq f(a)(a-b)$. Applying this to $a=u(x)$, $b=u(y)$ and integrating against the fractional kernel gives
\begin{equation}\label{eq:cr-F-subsolution}
	(-\Delta)^sF(u)\leq f(u)(-\Delta)^su=\lambda f(u)^2
	\quad\text{in }\Omega.
\end{equation}
The difference between the right and left sides is explicitly
\begin{align}
	&f(u(x))(-\Delta)^su(x)-(-\Delta)^sF(u(x))\nonumber\\
	&\quad=c_{n,s}\operatorname{PV}\!\int_{\mathbb R^n}
	\frac{F(u(y))-F(u(x))-f(u(x))(u(y)-u(x))}
	{|x-y|^{n+2s}}\,dy\geq0.
	\label{eq:cr-chain-defect}
\end{align}
Thus the remainder in the nonlocal chain rule has the sign we need.

Let $w$ be the solution of
\[
(-\Delta)^sw=\lambda f(u)^2\text{ in }\Omega,
\qquad w=0\text{ in }\mathbb R^n\setminus\Omega.
\]
Because $F(0)=0$, comparison in \eqref{eq:cr-F-subsolution} yields $0\leq F(u)\leq w$. The Green-operator estimate gives
\begin{equation}\label{eq:cr-F-infty}
	\|F(u)\|_\infty
	\leq\|w\|_\infty
	\leq C\lambda\|f(u)^2\|_{L^p(\Omega)}
	=C\lambda\|f(u)\|_{L^{2p}(\Omega)}^2
\end{equation}
for $1\le p<\infty$ with $p>n/(2s)$. If $n>2s$, take $2p=q_a$ in Proposition~\ref{prop:cr-energy}. The required strict inequality is equivalent to
\begin{align*}
	\frac{q_a}{2}>\frac{n}{2s}
	&\iff\frac{an}{n-2s}>\frac{n}{2s}\\
	&\iff 2sa>n-2s\\
	&\iff n<2s(a+1).
\end{align*}
If $n\leq2s$, the embeddings already described provide an admissible exponent. Consequently, under $n<2s(a+1)$,
\[
\|F(u)\|_\infty\leq C.
\]
Since $F$ is strictly increasing, $F(0)=0$, and $F(t)\to+\infty$ as $t\uparrow1$, its inverse is defined on $[0,\infty)$ and satisfies $F^{-1}(C)<1$. Hence
\begin{equation}\label{eq:cr-uniform-gap}
	\|u\|_\infty\leq F^{-1}(C)=:1-\delta<1.
\end{equation}
Finally, the parameters in \eqref{eq:cr-parameters} can be selected so that $n<2s(a+1)$ whenever
\begin{equation}\label{eq:cr-dimension}
	n<2s\bigl(2+\sqrt{\underline\gamma}\bigr).
\end{equation}
Indeed, first select $\tau<\underline\gamma$ sufficiently close to $\underline\gamma$, and then select $a<1+\sqrt\tau$ sufficiently close to $1+\sqrt\tau$. Because $\underline\gamma>1$, condition $n\leq6s$ is sufficient. Equality at the upper threshold in \eqref{eq:cr-dimension} is not included in the argument.

\subsection{The extremal solution}

Let $u_\lambda$ be the increasing minimal branch and $\lambda^*$ its extremal parameter. Let $\phi_1>0$ be a first Dirichlet eigenfunction of $(-\Delta)^s$, with eigenvalue $\lambda_1$. Testing the equation against $\phi_1$ gives
\begin{align*}
	\lambda f(0)\int_\Omega\phi_1\,dx
	&\leq\lambda\int_\Omega f(u_\lambda)\phi_1\,dx\\
	&=\lambda_1\int_\Omega u_\lambda\phi_1\,dx\\
	&\leq\lambda_1\int_\Omega\phi_1\,dx.
\end{align*}
Therefore $\lambda\leq\lambda_1/f(0)$ on the branch. We may use
\[
\Lambda=\lambda_1/f(0)
\]
in the preceding estimates. The resulting $\delta$ in \eqref{eq:cr-uniform-gap} is independent of $\lambda<\lambda^*$. Passing to the monotone limit gives
\[
u^*(x)=\lim_{\lambda\uparrow\lambda^*}u_\lambda(x)
\leq1-\delta.
\]
In particular, $f(u^*)$ is bounded. Applying the interior Schauder
estimates successively, we obtain the regularity allowed by that of $f$.
At the boundary we have the usual regularity for the fractional Dirichlet
problem with zero exterior values.

\section{A low-dimensional estimate without the CR condition}
\label{sec:no-cr-low}

We show next that, assuming convexity, we can dispense with the
Crandall--Rabinowitz condition in dimensions
\begin{equation}\label{eq:no-cr-dimension}
	n<3s.
\end{equation}
We use different nonlinear test functions here. No symmetry is required.

\begin{lemma}\label{lem:no-cr-ffprime}
	Suppose $f\in C^1([0,1))$ is convex, $f(0)>0$, $f'\geq0$, and $f(t)\to+\infty$ as $t\uparrow1$. Then every classical stable zero-exterior solution satisfies
	\begin{equation}\label{eq:no-cr-ffprime}
		\int_\Omega f(u)f'(u)\,dx\leq C,
	\end{equation}
	where $C$ depends only on $f$ and $|\Omega|$.
\end{lemma}
\begin{proof}
	Write $f_0=f(0)$ and set
	\[
	g(t)=f(t)-f_0,
	\qquad\Psi(t)=\int_0^t f'(r)^2\,dr.
	\]
	Lemma~\ref{lem:cr-nonlinear-test} gives
	\begin{equation}\label{eq:no-cr-D-integral}
		\int_\Omega D(u)\,dx\leq0,
		\qquad D(t)=f'(t)(f(t)-f_0)^2-f(t)\Psi(t).
	\end{equation}
	Convexity means that the continuous function $f'$ is nondecreasing. On every compact subinterval of $[0,1)$ it therefore defines a finite positive Lebesgue--Stieltjes measure $df'$. Define
	\[
	I(t)=\int_{(0,t]} f(r)\,df'(r).
	\]
	The Stieltjes integration-by-parts formula is applicable because $f$ is continuously differentiable and $f'$ is continuous and has bounded variation on $[0,t]$. There is no jump correction. It gives, term by term,
	\[
	f(t)f'(t)-f(0)f'(0)
	=\int_0^t f'(r)\,df(r)+\int_{(0,t]}f(r)\,df'(r)
	=\int_0^t f'(r)^2\,dr+I(t).
	\]
	Consequently,
	\[
	\Psi(t)=f'(t)f(t)-f'(0)f_0-I(t).
	\]
	Substitution and expansion yield
	\begin{align*}
		D(t)
		&=f'(t)\bigl(f(t)^2-2f_0f(t)+f_0^2\bigr)\\
		&\quad-f(t)\bigl(f'(t)f(t)-f'(0)f_0-I(t)\bigr)\\
		&=f(t)I(t)-2f_0f(t)f'(t)
		+f_0^2f'(t)+f_0f'(0)f(t).
	\end{align*}
	For $t$ sufficiently close to $1$, $f'(t)>0$ and therefore
	\begin{equation}\label{eq:no-cr-D-ratio}
		\frac{D(t)}{f(t)f'(t)}
		=\frac{I(t)}{f'(t)}-2f_0
		+\frac{f_0^2}{f(t)}+\frac{f_0f'(0)}{f'(t)}.
	\end{equation}
Let us see that $I(t)/f'(t)\to+\infty$. For this we need only use
the positivity of the measure $df'$. Given $M>0$, since $f(t)\to+\infty$
we may choose $T<1$ such that $f(t)\geq M$ for $t\geq T$. Thus,
	\begin{align*}
		I(t)&\geq\int_{(T,t]}f(r)\,df'(r)\\
		&\geq M\int_{(T,t]}df'(r)\\
		&=M\bigl(f'(t)-f'(T)\bigr).
	\end{align*}
	As proved above, $f'(t)\to+\infty$. Divide by $f'(t)$ and take the lower limit:
	\[
	\liminf_{t\uparrow1}\frac{I(t)}{f'(t)}\geq M.
	\]
	Since $M$ is arbitrary, $I/f'\to+\infty$. Formula~\eqref{eq:no-cr-D-ratio} then implies
	\[
	\frac{D(t)}{f(t)f'(t)}\longrightarrow+\infty.
	\]
	Thus $D(t)\geq f(t)f'(t)$ near $1$. On the remaining compact interval, continuity allows us to choose a constant $C_0$ such that
	\[
	D(t)\geq f(t)f'(t)-C_0
	\quad\text{for all }0\leq t<1.
	\]
	Integrating and using \eqref{eq:no-cr-D-integral} gives
	\[
	0\geq\int_\Omega D(u)\,dx
	\geq\int_\Omega f(u)f'(u)\,dx-C_0|\Omega|,
	\]
	which proves \eqref{eq:no-cr-ffprime}.
\end{proof}

\subsection{From the integral bound to separation}

Testing against the first eigenfunction gives $\lambda\le\lambda_1/f(0)$, as in Appendix~\ref{sec:branch}; thus the parameter is uniformly bounded in the following estimates. Convexity of $f$ and the nonlocal chain inequality imply
\[
(-\Delta)^s\bigl(f(u)-f(0)\bigr)
\leq f'(u)(-\Delta)^su
=\lambda f(u)f'(u)
\quad\text{in }\Omega.
\]
This inequality remains valid with only $f\in C^1$. Indeed, for each $\varepsilon>0$, convexity gives
\[
c_{n,s}\int_{|x-y|>\varepsilon}
\frac{f(u(x))-f(u(y))}{|x-y|^{n+2s}}\,dy
\leq f'(u(x))c_{n,s}\int_{|x-y|>\varepsilon}
\frac{u(x)-u(y)}{|x-y|^{n+2s}}\,dy.
\]
Multiply by a nonnegative smooth test function compactly supported in $\Omega$. The truncated operator applied to the classical solution $u$ converges locally to $(-\Delta)^su$. On the left, symmetrization and convergence of the bilinear form are legitimate because $f(u)-f(0)$ is a Lipschitz composition of the energy function $u$ on its compact range. Letting $\varepsilon\downarrow0$ proves the asserted inequality in distributions. Thus no second derivative of $f$ is used in this step.
The function $f(u)-f(0)$ vanishes outside $\Omega$. Comparison with the zero-exterior solution having right-hand side $\lambda f(u)f'(u)$, followed by Lemma~\ref{lem:no-cr-ffprime}, gives
\begin{equation}\label{eq:no-cr-Lq}
	\|f(u)\|_{L^q(\Omega)}\leq C_q
	\quad\text{for every }1\leq q<\frac{n}{n-2s},
	\qquad n>2s.
\end{equation}
Here we have used the estimate from $L^1$ into $L^q$ for the Green
operator below the limiting exponent. If $n=2s$, we may take any finite
$q$, while for $n<2s$ the boundedness of the Green function gives at
once $f(u)\in L^\infty$.

For $n>2s$, an exponent $q$ satisfying both
\[
\frac ns<q<\frac{n}{n-2s}
\]
exists if and only if
\begin{align*}
	\frac ns<\frac{n}{n-2s}
	&\iff n-2s<s\\
	&\iff n<3s.
\end{align*}
With such a $q$, the primitive comparison \eqref{eq:cr-F-subsolution} and the Green estimate give
\begin{align*}
	\|F(u)\|_\infty
	&\leq C\lambda\|f(u)^2\|_{L^{q/2}(\Omega)}\\
	&=C\lambda\|f(u)\|_{L^q(\Omega)}^2\leq C,
\end{align*}
since $q/2>n/(2s)$. The same conclusion follows at $n\leq2s$ from the available embeddings. If $F(1)=+\infty$, inversion gives a uniform bound $u\leq1-\delta$; the passage to the extremal limit is exactly the one given at the end of Section~\ref{sec:cr-global}.

We have thus proved the following result.
\begin{theorem}[Separation without symmetry or a CR condition]
	\label{thm:no-cr}
	Let $\Omega$ be bounded and $C^{1,1}$, and suppose
	$f\in C^1([0,1))$ is convex and nondecreasing, $f(0)>0$, and
	$F(1)=\infty$. If $n<3s$, every regular stable zero-exterior solution
	satisfies $\|F(u)\|_\infty\le C(\Omega,n,s,f)$ and
	$\|u\|_\infty\le1-\delta$. The same separation holds for the minimal
	extremal solution.
\end{theorem}
The proof above gives the a priori estimate. For the construction of the
minimal branch and the passage to the limit see Appendix~\ref{sec:branch}.
When $n=3s$ the two bounds on $q$ coincide and the argument no longer applies.

\section{Radial separation without a Crandall--Rabinowitz condition}
\label{sec:radial-no-cr}

We now consider the restricted fractional Laplacian in the ball.
It will be important in Lemma~\ref{lem:radial-source} that the solution
vanish on the whole complement of the ball, since this determines the
sign of its fractional Laplacian there. Let $n\ge2$, $0<s<1$, $a=1-2s$, and let
\[
d_s=2^{2s-1}\frac{\Gamma(s)}{\Gamma(1-s)}.
\]
For a function $u$ that vanishes outside $B_1$, write $U$ for its
Caffarelli--Silvestre extension. Thus
\[
\operatorname{div}(y^a\nabla U)=0\quad\hbox{in }\mathbb R^{n+1}_+,
\qquad U(x,0)=u(x),\qquad
(-\Delta)^s u=-d_s\lim_{y\downarrow0}y^aU_y.
\]
In radial coordinates $r=|x|$, the extension equation is
\begin{equation}\label{eq:radial-extension-equation}
	U_{rr}+\frac{n-1}{r}U_r+U_{yy}+\frac{a}{y}U_y=0.
\end{equation}
We shall prove the estimates for regular stable solutions and then apply
them to the minimal solutions. In this way we may let the parameter tend
to its extremal value without assuming any regularity of the extremal
solution.

\subsection{A uniform mass and energy bound}

\begin{lemma}\label{lem:radial-mass}
	Suppose that $0\le u<1$ is a regular, radially nonincreasing solution of
	\[
	(-\Delta)^s u=g\quad\hbox{in }B_1,
	\qquad u=0\quad\hbox{in }\mathbb R^n\setminus B_1,
	\]
	where $g\ge0$ is radially nonincreasing. Then
	\begin{equation}\label{eq:radial-mass-energy}
		\int_{B_1}g\,dx\le C_{n,s},\qquad
		d_s\int_{\mathbb R^{n+1}_+}y^a|\nabla U|^2\,dx\,dy
		=\int_{B_1}gu\,dx\le C_{n,s}.
	\end{equation}
	The constant is independent of the particular nonlinearity producing $g$.
\end{lemma}

\begin{proof}
	Let $\phi_1>0$ be the first Dirichlet eigenfunction of the restricted fractional
	Laplacian in $B_1$, normalized by $\int_{B_1}\phi_1\,dx=1$, and let $\mu_1$ be
	its eigenvalue. Testing the equation for $u$ with $\phi_1$ and using symmetry
	of the Dirichlet form gives
	\[
	\int_{B_1}g\phi_1\,dx
	=\mathcal E_s(u,\phi_1)
	=\mathcal E_s(\phi_1,u)
	=\mu_1\int_{B_1}u\phi_1\,dx\le\mu_1.
	\]
	Set $m_1=\min_{\overline B_{3/4}}\phi_1>0$ and
	$m_2=\int_{B_{1/2}}\phi_1\,dx>0$. Positivity on the inner ball yields
	\[
	\int_{B_{3/4}}g\,dx\le\frac{\mu_1}{m_1}.
	\]
	Since $g$ is nonincreasing in the radial variable,
	\[
	g(1/2)m_2
	\le\int_{B_{1/2}}g\phi_1\,dx\le\mu_1,
	\qquad
	\int_{B_1\setminus B_{3/4}}g\,dx
	\le |B_1|g(1/2)\le\frac{|B_1|\mu_1}{m_2}.
	\]
	Adding these inequalities proves the mass bound. Testing with $u$ and using
	$0\le u\le1$ gives
	\[
	d_s\int y^a|\nabla U|^2
	=\mathcal E_s(u,u)=\int_{B_1}gu\,dx
	\le\int_{B_1}g\,dx.
	\]
	Every integral without a specified domain in the extension variables is over
	$\mathbb R^{n+1}_+$.
\end{proof}

\subsection{A weighted estimate for the horizontal radial derivative}

\begin{lemma}[Weak tangential differentiation]\label{lem:weak-tangential-C1}
	Let $0<s<1$, let $f\in C^1([0,1))$, and let $u$ be a regular solution with
	$\|u\|_\infty<1$. On every cylinder compactly contained in
	$B_1\times[0,\infty)$, each horizontal derivative $U_{x_i}$ belongs to the
	weighted space $H^1(y^a)$ and satisfies
	\[
	\int y^a\nabla U_{x_i}\cdot\nabla\Psi
	=d_s^{-1}\lambda\int_{B_1}f'(u)u_{x_i}\Psi(x,0)\,dx
	\]
	for test functions whose horizontal support is compactly contained in $B_1$.
	Consequently, for a stable radially nonincreasing solution,
	\[
	(n-1)\int y^a\frac{U_r^2}{r^2}\eta^2
	\le\int y^aU_r^2|\nabla\eta|^2
	\]
	for every Lipschitz $\eta$ supported in $\overline B_\rho\times[0,Y]$
	with $\rho<1$ and $Y<\infty$. This conclusion does not require $u\in C^2$.
\end{lemma}

\begin{proof}
Let us first check that we may differentiate in the horizontal variables. Since
	$\|u\|_\infty<1$, both $f$ and $f'$ are bounded on the range of $u$.
	The bounded-source interior estimates and fractional Schauder estimates \cite{CaSi,ROS} give $u\in C^\theta_{\rm loc}$ for
	any $0<\theta<\min\{2s,1\}$. As long as $0<\theta<1$, composition with
	$f$ preserves this H\"older exponent because $f$ is Lipschitz on the range
	of $u$. Applying the interior fractional Schauder estimate repeatedly
	therefore increases the exponent by $2s$, with arbitrarily small losses at
	integer exponents. After finitely many iterations the exponent exceeds
	one. Thus $u\in C^{1,\alpha}_{\rm loc}$ for some $\alpha>0$ (and in fact
	for every $\alpha<\min\{2s,1\}$). Only the finiteness of the corresponding
	norms for the fixed solution is used here.
	
	Fix an interior cylinder and a smooth cutoff $\zeta$ supported in a slightly
	larger cylinder. For a horizontal coordinate direction, define
	\[
	D_hU(x,y)=\frac{U(x+he_i,y)-U(x,y)}h,
	\qquad D_hu(x)=\frac{u(x+he_i)-u(x)}h.
	\]
	Subtract the weak extension equations at $x+he_i$ and $x$ and divide by $h$.
	The resulting boundary coefficient is
	\[
	b_h(x)=\lambda\int_0^1
	f'\bigl(u(x)+t(u(x+he_i)-u(x))\bigr)\,dt,
	\qquad |b_h|\le L,
	\]
	where $L$ is finite for the fixed solution. Testing with
	$\zeta^2D_hU$ yields
	\[
	\int y^a\zeta^2|\nabla D_hU|^2
	=-2\int y^a\zeta D_hU\nabla D_hU\cdot\nabla\zeta
	+d_s^{-1}\int b_h\zeta(x,0)^2(D_hu)^2\,dx.
	\]
	The inequality $2AB\le\tfrac12A^2+2B^2$ gives
	\[
	\frac12\int y^a\zeta^2|\nabla D_hU|^2
	\le2\int y^a|\nabla\zeta|^2(D_hU)^2
	+d_s^{-1}L\int\zeta(x,0)^2(D_hu)^2\,dx.
	\]
	The first term is uniformly bounded for small $h$ by the local $L^2(y^a)$ norm of
	$U_{x_i}$, which is finite because $U\in H^1(y^a)$. The second term is
	uniformly bounded because $u\in C^1$ on the compact horizontal support.
	Hence $D_hU$ is bounded in $H^1(y^a)$ on the smaller cylinder.
	Weak compactness and the difference quotient characterization give
	$U_{x_i}\in H^1_{\rm loc}(y^a)$. Passing to the limit in the weak equation,
	using $b_h\to\lambda f'(u)$ locally uniformly, gives the displayed equation.
	The weighted trace map identifies the trace as $u_{x_i}$.
	
	Write $q_i=U_{x_i}$ and $c=|\nabla_xU|$. The weak chain rule for the
	Euclidean norm gives $c\in H^1_{\rm loc}(y^a)$ and
	$\sum_iq_i\nabla q_i=c\nabla c$ almost everywhere.
	Test each differentiated equation with $q_i\eta^2$ and sum in $i$:
	\[
	\int y^a\eta^2\sum_i|\nabla q_i|^2
	+2\int y^a\eta c\nabla c\cdot\nabla\eta
	=d_s^{-1}\lambda\int f'(u)|\nabla u|^2\eta(x,0)^2\,dx.
	\]
	Stability applied to $c\eta$ gives
	\[
	d_s^{-1}\lambda\int f'(u)|\nabla u|^2\eta(x,0)^2\,dx
	\le\int y^a\eta^2|\nabla c|^2
	+2\int y^a\eta c\nabla c\cdot\nabla\eta
	+\int y^ac^2|\nabla\eta|^2.
	\]
	Subtracting the common mixed term yields
	\[
	\int y^a\eta^2\left(\sum_i|\nabla q_i|^2-|\nabla c|^2\right)
	\le\int y^ac^2|\nabla\eta|^2.
	\]
	For radial $U$, and for $r>0$, the horizontal Hessian has eigenvalues
	$U_{rr}$ and $U_r/r$ (the latter with multiplicity $n-1$). For $r>0$, $c=|U_r|$. The Sobolev chain rule gives
	$|\nabla c|^2=|\nabla U_r|^2$ almost everywhere (also on the zero set,
	where the Sobolev gradient vanishes), and therefore
	\[
	\sum_i|\nabla q_i|^2
	=U_{rr}^2+(n-1)\frac{U_r^2}{r^2}+U_{ry}^2,
	\qquad |\nabla c|^2=U_{rr}^2+U_{ry}^2.
	\]
	The Hessian formula holds for $y>0$, $r>0$, and the identity involving
	the absolute value holds almost everywhere. Their difference equals
	$(n-1)U_r^2/r^2$. Substitution proves the claimed inequality; approximation
	and the established local energy bounds justify all nonsmooth tests.
\end{proof}

\begin{lemma}\label{lem:radial-weighted-energy}
	Suppose, in addition, that $g=\lambda f(u)$, that $f$ is $C^1$ on the range of
	$u$, and that $u$ is stable. If
	\begin{equation}\label{eq:alpha-range-radial}
		1\le\alpha<1+\sqrt{n-1},
	\end{equation}
	then
	\begin{equation}\label{eq:radial-weighted-energy}
		\int_0^\infty\int_{B_{3/4}}
		y^a r^{-2\alpha}U_r^2\,dx\,dy\le C_{n,s,\alpha}.
	\end{equation}
\end{lemma}

\begin{proof}
	Lemma~\ref{lem:weak-tangential-C1} yields
	\begin{equation}\label{eq:radial-geometric-stability}
		(n-1)\int y^a\frac{U_r^2\eta^2}{r^2}
		\le\int y^aU_r^2|\nabla\eta|^2.
	\end{equation}
	The weak tangential differentiation argument is applied separately to each
	regular solution. Bounds on $f'$ used to justify that argument need not be
	uniform along the branch: the coefficient has disappeared from
	\eqref{eq:radial-geometric-stability}.
	
	Choose a radial cutoff $\chi$ which equals one for $r\le3/4$ and zero for
	$r\ge7/8$. For $0<\varepsilon<1/2$, set
	\[
	q_\varepsilon(r)=
	\begin{cases}
		\varepsilon^{-\alpha}r,&0\le r<\varepsilon,\\
		r^{1-\alpha},&r\ge\varepsilon,
	\end{cases}
	\qquad \eta_\varepsilon(r)=q_\varepsilon(r)\chi(r).
	\]
	One initially multiplies this function by a cutoff in $y$ that equals one
	on $[0,Y]$ and zero on $[2Y,\infty)$. For fixed $\varepsilon$, the additional
	term in \eqref{eq:radial-geometric-stability} is bounded by
	$C_\varepsilon Y^{-2}\int y^aU_r^2$, which tends to zero as $Y\to\infty$.
	The horizontal and vertical derivatives of the two cutoffs are
	orthogonal, so their squared-gradient contributions add without a mixed
	term. On the left use Fatou's lemma as $Y\to\infty$; on the right the
	horizontal contribution converges by dominated convergence for fixed
	$\varepsilon$. Thus the height cutoff can be removed. Smooth approximation justifies the
	Lipschitz corners. For fixed $\varepsilon$, the function $q_\varepsilon$
	and its derivative are bounded. Thus $|\nabla_xU|\eta_\varepsilon$ with the height cutoff is admissible
	by Lemma~\ref{lem:weak-tangential-C1}; no pointwise second derivative of
	the trace at the axis is required.
	
	On $\varepsilon<r<3/4$ we have
	\[
	\frac{\eta_\varepsilon^2}{r^2}=r^{-2\alpha},
	\qquad |\eta_\varepsilon'|^2=(1-\alpha)^2r^{-2\alpha}.
	\]
	On $r<\varepsilon$, both expressions equal $\varepsilon^{-2\alpha}$.
	Consequently, \eqref{eq:radial-geometric-stability} yields
	\begin{align*}
		&\bigl(n-1-(\alpha-1)^2\bigr)
		\int_0^\infty\int_{B_{3/4}\setminus B_\varepsilon}
		y^ar^{-2\alpha}U_r^2\,dx\,dy\\
		&\hspace{12mm}+(n-2)\varepsilon^{-2\alpha}
		\int_0^\infty\int_{B_\varepsilon}y^aU_r^2\,dx\,dy
		\le C_{n,\alpha}
		\int_0^\infty\int_{B_{7/8}\setminus B_{3/4}}y^aU_r^2\,dx\,dy.
	\end{align*}
	The second term on the left is nonnegative, including when $n=2$.
	The coefficient of the first term is positive by
	\eqref{eq:alpha-range-radial}. The right-hand side is bounded by
	Lemma~\ref{lem:radial-mass}. Discarding the nonnegative second term and
	letting $\varepsilon\downarrow0$ proves the assertion.
\end{proof}

\subsection{A fractional kernel coefficient strictly smaller than one}

We shall need the following computation of the coefficient in the
weighted estimate of Sanz-Perela \cite{SP}. We give the details since
it is essential for our purpose that this coefficient be strictly less than one.

\begin{lemma}\label{lem:radial-kernel-coefficient}
	For $0<\beta<n$, define
	\begin{equation}\label{eq:kernel-A}
		A_{n,s,\beta}
		=\beta p_{n,1-s}\int_{\mathbb R^{n+1}_+}
		\frac{y^{a+2}}{(|x|^2+y^2)^{(\beta+2)/2}
			(|x-e|^2+y^2)^{(n+2-2s)/2}}\,dx\,dy,
	\end{equation}
	where $e$ is any unit vector and
	$p_{n,1-s}=\Gamma((n+2-2s)/2)/(\pi^{n/2}\Gamma(1-s))$.
	Then
	\begin{equation}\label{eq:kernel-A-range}
		A_{n,s,\beta}=\frac{2(1-s)}{n+2-2s-\beta}\in(0,1),
		\qquad 1-A_{n,s,\beta}=\frac{n-\beta}{n+2-2s-\beta}>0.
	\end{equation}
	Moreover, if $w$ is a sufficiently regular decaying function, $W$ its
	$s$-harmonic extension, and $h=(-\Delta)^s w$, then, whenever the following
	integrals are absolutely convergent,
	\begin{equation}\label{eq:vertical-kernel-identity}
		-d_s\beta\int_{\mathbb R^{n+1}_+}
		y^a(|x|^2+y^2)^{-(\beta+2)/2}yW_y\,dx\,dy
		=A_{n,s,\beta}\int_{\mathbb R^n}h(z)|z|^{-\beta}\,dz.
	\end{equation}
\end{lemma}

\begin{proof}
	The conjugate extension formula is
	\begin{equation}\label{eq:vertical-poisson-formula}
		-d_s W_y(x,y)
		=p_{n,1-s}\,y\int_{\mathbb R^n}
		\frac{h(z)}{(|x-z|^2+y^2)^{(n+2-2s)/2}}\,dz.
	\end{equation}
To see this, recall that $-d_sy^aW_y$ satisfies the extension equation with weight
	$y^{-a}$ and trace $h$. Its Poisson kernel is
	$p_{n,1-s}y^{2-2s}(|x-z|^2+y^2)^{-(n+2-2s)/2}$.
	Dividing by $y^a$ gives \eqref{eq:vertical-poisson-formula}, since
	$2-2s-a=1$.
	Multiplying this identity by
	$\beta y^{a+1}(|x|^2+y^2)^{-(\beta+2)/2}$, integrating, and applying Fubini's
	theorem gives the left-hand side of \eqref{eq:vertical-kernel-identity} as
	\[
	\int_{\mathbb R^n}h(z)\,\beta p_{n,1-s}
	\int_{\mathbb R^{n+1}_+}
	\frac{y^{a+2}\,dx\,dy}
	{(|x|^2+y^2)^{(\beta+2)/2}
		(|x-z|^2+y^2)^{(n+2-2s)/2}}\,dz.
	\]
	For $z\ne0$, make the substitution $x=|z|X$, $y=|z|Y$.
	The power of $|z|$ in the inner integral is
	\[
	(a+2)+(n+1)-(\beta+2)-(n+2-2s)=-\beta.
	\]
	A rotation maps $z/|z|$ to $e$, proving
	\eqref{eq:vertical-kernel-identity} once the coefficient is evaluated.
	
It remains to compute the coefficient. For this, let
	\[
	p=\frac{\beta+2}{2},\qquad q=\frac{n+2-2s}{2},
	\qquad
	I=\int_{\mathbb R^{n+1}_+}
	\frac{y^{3-2s}}{(|x|^2+y^2)^p(|x-e|^2+y^2)^q}\,dx\,dy.
	\]
	Use the elementary Laplace integral
	$A^{-p}=\Gamma(p)^{-1}\int_0^\infty t^{p-1}e^{-tA}\,dt$
	for both denominator factors. All integrands are positive, so Tonelli's
	theorem applies before convergence has been established. Completing the
	square gives
	\[
	t|x|^2+v|x-e|^2
	=(t+v)\left|x-\frac{v}{t+v}e\right|^2+\frac{tv}{t+v},
	\]
	and hence
	\[
	\int_{\mathbb R^n}e^{-t|x|^2-v|x-e|^2}\,dx
	=\left(\frac\pi{t+v}\right)^{n/2}e^{-tv/(t+v)}.
	\]
	The integral in $y$ is
	\[
	\int_0^\infty y^{3-2s}e^{-(t+v)y^2}\,dy
	=\frac{\Gamma(2-s)}{2(t+v)^{2-s}}.
	\]
	Since $n/2+2-s=q+1$, we obtain
	\[
	I=\frac{\pi^{n/2}\Gamma(2-s)}{2\Gamma(p)\Gamma(q)}
	\int_0^\infty\int_0^\infty
	t^{p-1}v^{q-1}(t+v)^{-q-1}e^{-tv/(t+v)}\,dt\,dv.
	\]
	Now set $T=t+v$ and $\vartheta=t/(t+v)$. Then
	$t=T\vartheta$, $v=T(1-\vartheta)$, the Jacobian equals $T$, and
	\[
	t^{p-1}v^{q-1}(t+v)^{-q-1}\,dt\,dv
	=T^{p-2}\vartheta^{p-1}(1-\vartheta)^{q-1}\,dT\,d\vartheta.
	\]
	Because $p-1=\beta/2>0$,
	\[
	\int_0^\infty T^{p-2}e^{-T\vartheta(1-\vartheta)}\,dT
	=\Gamma(\beta/2)\,[\vartheta(1-\vartheta)]^{-\beta/2}.
	\]
	The remaining integral is
	\[
	\int_0^1\vartheta^0(1-\vartheta)^{q-1-\beta/2}\,d\vartheta
	=\frac1{q-\beta/2}.
	\]
	It is finite since $q-\beta/2=(n+2-2s-\beta)/2>0$.
	Combining all factors and using
	$\Gamma(p)=(\beta/2)\Gamma(\beta/2)$ gives
	\begin{align*}
		A_{n,s,\beta}
		&=\beta\frac{\Gamma(q)}{\pi^{n/2}\Gamma(1-s)}
		\frac{\pi^{n/2}\Gamma(2-s)\Gamma(\beta/2)}
		{2\Gamma(p)\Gamma(q)(q-\beta/2)}\\
		&=\frac{\Gamma(2-s)}{\Gamma(1-s)(q-\beta/2)}
		=\frac{1-s}{q-\beta/2}
		=\frac{2(1-s)}{n+2-2s-\beta}.
	\end{align*}
	Finally, $\beta<n$ is exactly the condition making this number smaller
than one. In particular, the integral in \eqref{eq:kernel-A} is finite,
positive and independent of the choice of the unit vector. We have simply
evaluated the kernel occurring in the weighted estimate of \cite{SP},
using the same extension principle.
\end{proof}

\subsection{The whole-space conormal representation}

\begin{lemma}[No boundary measure for a regular zero-exterior solution]
	\label{lem:global-conormal}
	Let $u$ be a regular zero-exterior solution in $B_1$ with
	$g=\lambda f(u)$ and $f\in C^1$ on its compact range. Then the
	distribution $h=(-\Delta)^su$ on $\mathbb R^n$ is the $L^1$ function
	\[
	h=g\quad\hbox{in }B_1,\qquad
	h(z)=-c_{n,s}\int_{B_1}\frac{u(x)}{|x-z|^{n+2s}}\,dx
	\quad(z\notin\overline B_1).
	\]
	There is no additional distribution supported on $\partial B_1$.
	For every $y>0$ its extension satisfies
	\[
	-d_s y^a U_y=P_{1-s}(\cdot,y)*h.
	\]
	The constants used to justify these identities may depend on the
	individual solution; no such constants enter the uniform estimate below.
\end{lemma}
\begin{proof}
	For this fixed solution $g$ is bounded. Boundary regularity
	\cite{ROSboundary} gives $u\in C^s(\mathbb R^n)$ and
	$|u(x)|\le C\operatorname{dist}(x,\partial B_1)^s$ in $B_1$.
	Since $f$ is Lipschitz on the range, $g$ is $C^s$ in $B_1$.
	Choose $0<\eta<\min\{s,2-2s\}$ with $2s+\eta$ noninteger.
	The scaled interior Schauder estimate applied in
	$B_{d/2}(x)$, where $d=\operatorname{dist}(x,\partial B_1)$,
	gives
	\[
	\|u(x+d\,\cdot)\|_{C^{2s+\eta}(B_{1/4})}\le C d^s.
	\]
	Here the scaled tail has the same bound: near $x$, use
	$|u(x+dz)|\le C d^s(1+|z|)^s$; its integral against
	$(1+|z|)^{-n-2s}$ is finite. The scaled source is bounded in
	$C^\eta$ by $C d^{2s}$, which is at most $C d^s$ for $d\le1$.
	This explains the dependence and scaling of the Schauder estimate.
	
	Write $L_\epsilon$ for the singular integral with $|x-z|>\epsilon$.
	For $\epsilon<d/4$, symmetrize the part with $|x-z|<d/4$.
	Its second difference is bounded by
	$C d^{-s-\eta}|x-z|^{2s+\eta}$, and its integral is at most
	$C d^{-s-\eta}\int_0^{d/4}r^{\eta-1}\,dr\le C d^{-s}$.
	For the remaining radii use the global $C^s$ bound, obtaining
	$C\int_{d/4}^1r^{-s-1}\,dr+C\le C d^{-s}$.
	If $\epsilon\ge d/4$, the same global bound gives this estimate
	directly. Outside the ball, positivity and the boundary growth estimate
	give $|L_\epsilon u(z)|\le C\operatorname{dist}(z,B_1)^{-s}$
	near the boundary and $C|z|^{-n-2s}$ at infinity.
	Thus $L_\epsilon u$ is dominated, independently of $\epsilon$, by an
	integrable function on $\mathbb R^n$: the collar integral
	$\int_0^1d^{-s}\,dd$ is finite because $s<1$.
	Away from the boundary, $L_\epsilon u$ converges to the displayed
	function $h$. Dominated convergence gives convergence in $L^1$.
	On the other hand, symmetry gives
	$\int L_\epsilon u\,\varphi=\int uL_\epsilon\varphi
	\to\int u(-\Delta)^s\varphi$ for every smooth compactly supported
	$\varphi$. This identifies the full distribution and excludes a
	boundary measure.
	
To verify the last assertion, recall that the Fourier multiplier of $P_s$ is
	$m_s(t)=2^{1-s}t^sK_s(t)/\Gamma(s)$, where $K_s$ is the
	modified Bessel function. The identity
	$(t^sK_s(t))'=-t^sK_{s-1}(t)$ and $K_{s-1}=K_{1-s}$ give
	\[
	-d_s y^{1-2s}\partial_y m_s(y|\xi|)
	=|\xi|^{2s}m_{1-s}(y|\xi|).
	\]
	Since $\widehat h=|\xi|^{2s}\widehat u$, Fourier transformation
	proves the asserted convolution identity in distributions. Both sides
	are smooth for $y>0$, so the identity holds there pointwise.
	The multiplier formula follows by Fourier transformation of the
	Poisson kernel in \eqref{pre:poisson}; it is the standard extension
	multiplier of \cite{CS}. This also justifies
	\eqref{eq:vertical-poisson-formula} for the solutions used here.
\end{proof}

\subsection{A weighted estimate for the source}

\begin{lemma}\label{lem:radial-source}
	Under the assumptions of Lemma~\ref{lem:radial-weighted-energy}, let $\alpha$
	satisfy \eqref{eq:alpha-range-radial}, and suppose that
	\begin{equation}\label{eq:beta-range-radial}
		0<\beta<n,\qquad 2(\beta+s-\alpha)<n.
	\end{equation}
	Then
	\begin{equation}\label{eq:source-weighted-radial}
		\int_{B_1}g(x)|x|^{-\beta}\,dx\le C_{n,s,\alpha,\beta}.
	\end{equation}
	Consequently,
	\begin{equation}\label{eq:source-pointwise-radial}
		g(r)\le C_{n,s,\alpha,\beta}r^{\beta-n}
		\qquad(0<r<1).
	\end{equation}
\end{lemma}

\begin{proof}
Let us first choose the radius of the cylinder. Writing the global
energy estimate in polar coordinates, we have
	\[
	\int_{1/2}^{5/8}\int_0^\infty y^aU_r(R,y)^2\,dy\,dR\le C_{n,s}.
	\]
	Therefore some $R\in[1/2,5/8]$ satisfies
	\begin{equation}\label{eq:chosen-cylinder-radius}
		\int_0^\infty y^aU_r(R,y)^2\,dy\le C_{n,s}.
	\end{equation}
	The radius may depend on $u$, but all constants are independent of that
	choice. Put $\mathcal C_R=B_R\times(0,1)$ and
	$\psi_\varepsilon=(r^2+y^2+\varepsilon)^{-\beta/2}$.
	For fixed $\varepsilon>0$, first integrate on $B_R\times(\delta,1)$.
	By Lemma~\ref{lem:global-conormal}, the bottom flux is
	$P_{1-s}(\cdot,\delta)*h$, which tends to $h$ in $L^1(\mathbb R^n)$
	as $\delta\downarrow0$. The bottom weight converges uniformly for this
	fixed $\varepsilon$. The side integral converges by
	\eqref{eq:chosen-cylinder-radius} and $\int_0^1y^a\,dy<\infty$.
	The volume integrals converge by the energy bound and the boundedness
	of $\nabla\psi_\varepsilon$ on the cylinder.
	Integrating $\operatorname{div}(y^a\nabla U)=0$ against
	$d_s\psi_\varepsilon$ in $\mathcal C_R$ yields
	\begin{align}
		\int_{B_R}g(r)(r^2+\varepsilon)^{-\beta/2}\,dx
		&=-T_\varepsilon-S_\varepsilon
		+J_{r,\varepsilon}+J_{y,\varepsilon},\label{eq:cylinder-source-identity}\\
		T_\varepsilon
		&=d_s\int_{B_R}U_y(r,1)(r^2+1+\varepsilon)^{-\beta/2}\,dx,\nonumber\\
		S_\varepsilon
		&=d_s\int_0^1\int_{\partial B_R}
		y^aU_r(R,y)(R^2+y^2+\varepsilon)^{-\beta/2}\,d\sigma\,dy,\nonumber\\
		J_{r,\varepsilon}
		&=-d_s\beta\int_{\mathcal C_R}
		y^a(r^2+y^2+\varepsilon)^{-(\beta+2)/2}rU_r\,dx\,dy,\nonumber\\
		J_{y,\varepsilon}
		&=-d_s\beta\int_{\mathcal C_R}
		y^a(r^2+y^2+\varepsilon)^{-(\beta+2)/2}yU_y\,dx\,dy.\nonumber
	\end{align}
	The derivative of the extension Poisson kernel at height $1$ gives
	$|U_y(x,1)|\le C_{n,s}\|u\|_{L^1}\le C_{n,s}$, so
	$|T_\varepsilon|\le C$. For the side term, $R\ge1/2$ and
	\eqref{eq:chosen-cylinder-radius} give
	\begin{align*}
		|S_\varepsilon|
		&\le C\int_0^1y^a|U_r(R,y)|\,dy\\
		&\le C\left(\int_0^1y^aU_r(R,y)^2\,dy\right)^{1/2}
		\left(\int_0^1y^a\,dy\right)^{1/2}\le C,
	\end{align*}
	since $a>-1$.
	
	For the horizontal term, the Cauchy--Schwarz inequality gives
	\begin{align*}
		|J_{r,\varepsilon}|^2
		&\le d_s^2\beta^2
		\left(\int_{\mathcal C_R}y^ar^{-2\alpha}U_r^2\,dx\,dy\right)
		\left(\int_{\mathcal C_R}
		\frac{y^ar^{2+2\alpha}}{(r^2+y^2+\varepsilon)^{\beta+2}}\,dx\,dy\right).
	\end{align*}
	The first factor is bounded by Lemma~\ref{lem:radial-weighted-energy}.
	For the second factor, use $r^2\le r^2+y^2$ and then $y=rt$:
	\begin{align*}
		\int_{\mathcal C_R}\frac{y^ar^{2+2\alpha}}
		{(r^2+y^2+\varepsilon)^{\beta+2}}\,dx\,dy
		&\le\int_{B_R}\int_0^\infty
		\frac{y^ar^{2\alpha}}{(r^2+y^2)^{\beta+1}}\,dy\,dx\\
		&=|\mathbb S^{n-1}|
		\left(\int_0^R r^{n-1-2s+2\alpha-2\beta}\,dr\right)
		\left(\int_0^\infty\frac{t^{1-2s}}{(1+t^2)^{\beta+1}}\,dt\right)\\
		&=\frac{|\mathbb S^{n-1}|R^{n-2s+2\alpha-2\beta}}
		{n-2s+2\alpha-2\beta}\,
		\frac{B(1-s,\beta+s)}2<\infty.
	\end{align*}
	The last denominator is positive precisely by
	\eqref{eq:beta-range-radial}. Hence $|J_{r,\varepsilon}|\le C$.
	
	It remains to control the vertical term. Extend
	$h=(-\Delta)^su$ to the whole space. In $B_1$, $h=g$, whereas for
	$z\notin\overline B_1$,
	\begin{equation}\label{eq:exterior-negative-source}
		h(z)=-c_{n,s}\int_{B_1}\frac{u(x)}{|x-z|^{n+2s}}\,dx\le0.
	\end{equation}
	The representation \eqref{eq:vertical-poisson-formula} and positivity of its
	kernel therefore imply
	\begin{align*}
		\limsup_{\varepsilon\downarrow0}J_{y,\varepsilon}
		&\le\beta p_{n,1-s}\int_{B_1}g(z)
		\int_{\mathbb R^{n+1}_+}
		\frac{y^{a+2}\,dx\,dy}
		{(r^2+y^2)^{(\beta+2)/2}
			(|x-z|^2+y^2)^{(n+2-2s)/2}}\,dz\\
		&=A_{n,s,\beta}\int_{B_1}g(z)|z|^{-\beta}\,dz.
	\end{align*}
Note first that the last integral is finite for each regular solution,
since $g$ is bounded and $\beta<n$. By Lemma~\ref{lem:global-conormal}
the representation in the whole space has no additional boundary term.
Thus, for each $\varepsilon>0$, we may drop the nonpositive contribution
from the exterior of the ball. We may now enlarge the domain of integration
and apply Tonelli's theorem, since the remaining integrand is nonnegative.
Finally, replacing the weight by the larger one corresponding to
$\varepsilon=0$, we see that the bound $A_{n,s,\beta}M_\beta$ holds
even before taking the upper limit. This avoids passing to the limit
under an integral whose integrand changes sign.
	
	Taking limits in \eqref{eq:cylinder-source-identity}, adding the integral
	on $B_1\setminus B_R$, and using $R\ge1/2$ gives, with
	$M_\beta=\int_{B_1}g|x|^{-\beta}\,dx$,
	\[
	M_\beta\le2^\beta\int_{B_1}g\,dx+C+A_{n,s,\beta}M_\beta.
	\]
	Lemma~\ref{lem:radial-kernel-coefficient} shows that $1-A_{n,s,\beta}>0$.
	Dividing by this number proves \eqref{eq:source-weighted-radial}.
	Finally, because $g$ is radially nonincreasing,
	\[
	M_\beta\ge\int_{B_r}g(|x|)|x|^{-\beta}\,dx
	\ge g(r)|\mathbb S^{n-1}|\int_0^r t^{n-1-\beta}\,dt
	=g(r)\frac{|\mathbb S^{n-1}|}{n-\beta}r^{n-\beta}.
	\]
	Solving for $g(r)$ proves \eqref{eq:source-pointwise-radial}.
\end{proof}

\subsection{A modulus at the center and an estimate for the primitive}

\begin{lemma}\label{lem:radial-potential-modulus}
	Suppose that $n\ge2$, $0<s<1$, $u=0$ outside $B_1$, $0\le u\le1$, and
	$(-\Delta)^su=g$ in $B_1$, where $g$ is nonnegative and radially
	nonincreasing. Assume
	\[
	g(r)\le M r^{-k},\qquad 0<k<2s,\qquad 0<2s-k<1.
	\]
	Then, for $0<r\le1/4$,
	\begin{equation}\label{eq:radial-center-modulus}
		|u(0)-u(r)|\le C_{n,s,k}(M+1)r^{2s-k}.
	\end{equation}
\end{lemma}

\begin{proof}
	Since $n>2s$, let
	\[
	V(x)=\kappa_{n,s}\int_{B_1}|x-z|^{2s-n}g(z)\,dz
	\]
	be the whole-space Riesz potential. Its kernel and source are radially
	nonincreasing, so their convolution attains its maximum at zero. This
	convolution fact follows, for example, by writing both functions as
	integrals of indicators of concentric balls: the intersection of two balls
	has maximal volume when their centers coincide. Consequently,
	\[
	0\le V(x)\le V(0)
	\le\kappa_{n,s}|\mathbb S^{n-1}|M
	\int_0^1r^{2s-k-1}\,dr
	=\frac{\kappa_{n,s}|\mathbb S^{n-1}|M}{2s-k}.
	\]
	The bounded function $H=V-u$ is $s$-harmonic in $B_1$.
	Its Poisson representation in $B_{1/2}$ gives
	\[
	|H(x)-H(0)|\le C_{n,s,k}(M+1)|x|\qquad(|x|\le1/4).
	\]
	To see the derivative bound directly, the Poisson kernel for a ball $B_R$ is
	\[
	P_R(x,z)=b_{n,s}\frac{(R^2-|x|^2)^s}
	{(|z|^2-R^2)^s|x-z|^n},\qquad |x|<R<|z|.
	\]
	Here $b_{n,s}=\Gamma(n/2)\sin(\pi s)/\pi^{n/2+1}$ is the ball Poisson
	normalization, distinct from the singular-integral normalization.
	For $|x|\le R/2$,
	\[
	|\nabla_xP_R(x,z)|\le\frac{C_{n,s}}R P_R(x,z),
	\qquad\int_{|z|>R}P_R(x,z)\,dz=1.
	\]
	Differentiating the Poisson representation proves the asserted estimate
	for $H$.
	
	It remains to estimate $V(x)-V(0)$. Write $r=|x|$ and split its integral into
	$|z|\le2r$ and $|z|>2r$. The part with the kernel $|z|^{2s-n}$ on the first
	set is at most
	\[
	CM\int_0^{2r}\rho^{2s-k-1}\,d\rho\le CM r^{2s-k}.
	\]
	For the kernel $|x-z|^{2s-n}$, split $B_{2r}$ into
	$|z|\le r/2$, $|z-x|\le r/2$, and the remaining set. On the first set,
	$|x-z|\ge r/2$; on the second set, $|z|\ge r/2$; and on the last set both
	quantities are at least $r/2$. These observations give respectively
	\[
	CMr^{2s-n}\int_0^{r/2}\rho^{n-k-1}\,d\rho,
	\qquad CMr^{-k}\int_0^{r/2}\rho^{2s-1}\,d\rho,
	\qquad CMr^{2s-n-k}|B_{2r}|.
	\]
	Each expression is bounded by $CMr^{2s-k}$.
	
	On $|z|>2r$, the mean value theorem and
	$|z-\theta x|\ge|z|/2$ for $0\le\theta\le1$ give
	\[
	\bigl||x-z|^{2s-n}-|z|^{2s-n}\bigr|
	\le C_{n,s}r|z|^{2s-n-1}.
	\]
	Writing $\delta=2s-k\in(0,1)$, the far integral is therefore bounded by
	\[
	CMr\int_{2r}^1\rho^{\delta-2}\,d\rho
	=\frac{CMr}{1-\delta}\bigl((2r)^{\delta-1}-1\bigr)
	\le C_{n,s,k}Mr^\delta.
	\]
	Combining the near and far estimates gives
	$|V(x)-V(0)|\le CMr^{2s-k}$. Finally $r\le r^{2s-k}$ for $r\le1$, so
	$u=V-H$ satisfies \eqref{eq:radial-center-modulus}.
\end{proof}

\subsection{Proof of Theorem~\ref{thm:radial}}

Recall that we wish to prove
\begin{equation}\label{eq:radial-primitive-uniform}
	\lambda F(\|u\|_{L^\infty(B_1)})\le C_{n,s}
\end{equation}
for every regular stable radial solution in the statement, and
\begin{equation}\label{eq:radial-extremal-separated}
	F(\|u^*\|_{L^\infty(B_1)})\le C_{n,s}/\lambda^*,
	\qquad \|u^*\|_{L^\infty(B_1)}<1
\end{equation}
for the minimal extremal limit.

\begin{proof}
	The dimensional inequality needed below is
	\begin{equation}\label{eq:radial-dimension-gap}
		d_n:=1+\sqrt{n-1}-\frac n2>0.
	\end{equation}
	For $n\ge2$, it is equivalent to
	\[
	\left(\frac n2-1\right)^2<n-1
	\quad\Longleftrightarrow\quad n^2-8n+8<0
	\quad\Longleftrightarrow\quad 4-2\sqrt2<n<4+2\sqrt2.
	\]
	Since $n$ is an integer at least two, this is precisely $2\le n\le6$.
	Choose, once and for all,
	\begin{equation}\label{eq:radial-epsilon-choice}
		0<\varepsilon<\min\{s,1-s,d_n/2\},\qquad
		\alpha=\frac n2+2\varepsilon,\qquad
		\beta=n-s+\varepsilon.
	\end{equation}
	Then $1\le\alpha<1+\sqrt{n-1}$, $0<\beta<n$, and
	\[
	2(\beta+s-\alpha)
	=2\left(n-s+\varepsilon+s-\frac n2-2\varepsilon\right)
	=n-2\varepsilon<n.
	\]
	Lemma~\ref{lem:radial-source}, applied to $g=\lambda f(u)$, yields
	\begin{equation}\label{eq:radial-source-small-power}
		g(r)\le C_{n,s}r^{-s+\varepsilon}.
	\end{equation}
	The constant depends on our fixed choice of $\varepsilon$, which depends
	only on $n,s$.
	Set $k=s-\varepsilon>0$. Then
	$2s-k=s+\varepsilon\in(0,1)$. Lemma~\ref{lem:radial-potential-modulus} gives
	\begin{equation}\label{eq:radial-modulus-small-power}
		W(r):=u(0)-u(r)\le C_{n,s}r^{s+\varepsilon},
		\qquad 0\le r\le1/4.
	\end{equation}
	Radial monotonicity gives $W\ge0$ and $W'=-u_r\ge0$.
	Let $R_0=1/4$. By the chain rule for $F(u(r))$,
	\begin{align*}
		\lambda\bigl(F(u(0))-F(u(R_0))\bigr)
		&=\int_0^{R_0}\lambda f(u(r))(-u_r(r))\,dr\\
		&=\int_0^{R_0}g(r)W'(r)\,dr
		\le C\int_0^{R_0}r^{-k}W'(r)\,dr.
	\end{align*}
	For $0<\rho<R_0$, integration by parts gives
	\begin{align*}
		\int_\rho^{R_0}r^{-k}W'(r)\,dr
		&=R_0^{-k}W(R_0)-\rho^{-k}W(\rho)
		+k\int_\rho^{R_0}r^{-k-1}W(r)\,dr\\
		&\le C R_0^{2\varepsilon}
		+Ck\int_\rho^{R_0}r^{-s+\varepsilon-1+s+\varepsilon}\,dr\\
		&=C R_0^{2\varepsilon}
		+\frac{Ck}{2\varepsilon}
		(R_0^{2\varepsilon}-\rho^{2\varepsilon})\le C_{n,s}.
	\end{align*}
	The negative term $-\rho^{-k}W(\rho)$ was simply discarded; alternatively,
	\eqref{eq:radial-modulus-small-power} shows that its absolute value tends to
	zero at rate $\rho^{2\varepsilon}$. Monotone convergence now yields
	\[
	\lambda\bigl(F(u(0))-F(u(R_0))\bigr)\le C_{n,s}.
	\]
	Since $f$ is nondecreasing and $0\le u(R_0)\le1$,
	\[
	\lambda F(u(R_0))
	\le\lambda u(R_0)f(u(R_0))\le g(R_0)\le C_{n,s}.
	\]
	Adding proves \eqref{eq:radial-primitive-uniform}.
	
	For the minimal branch, radial symmetry and radial monotonicity follow from
	those of the ball, the zero exterior condition, and the radial monotone iteration proved in Appendix~\ref{sec:branch}. Apply
	\eqref{eq:radial-primitive-uniform} to every $\lambda<\lambda^*$. For each
	fixed $x\in B_1$,
	\[
	\lambda F(u_\lambda(x))\le\lambda F(u_\lambda(0))\le C_{n,s}.
	\]
	Let $\lambda\uparrow\lambda^*$. Monotone convergence of $u_\lambda$ and
	continuity of $F$ on $[0,1)$, interpreted with $F(1)=+\infty$, give
	$\lambda^*F(u^*(x))\le C_{n,s}$. Hence
	\[
	u^*(x)\le F^{-1}(C_{n,s}/\lambda^*)<1,
	\]
	where, if necessary, the right inverse of the increasing primitive is used.
	This bound is uniform in $x$ and establishes
	\eqref{eq:radial-extremal-separated}.
\end{proof}

\begin{remark}
Here it is important that we have estimated the primitive $F$.
Indeed, an $L^\infty$ bound for $u$ alone would give no information on contact
with the singular value, since we already know that $0\le u^*\le1$.
Note also that the restriction on the dimension is independent of $s$.
It comes from the choice $\alpha>n/2$, and cannot be read off by replacing
$n$ by $n/s$ in the local result. We do not know from this argument
whether $n\le6$ is optimal for each fixed fractional order.
\end{remark}

\appendix
\section{Construction and stability of the minimal branch}
\label{sec:branch}

For completeness we construct the minimal solutions of the problem
for the restricted fractional Laplacian and define the extremal solution
appearing in our results. Let $\Omega$ be a bounded $C^{1,1}$ domain and assume
\[
f\in C^1([0,1)),\qquad f(0)>0,\qquad f'\geq0,\qquad f\ \text{convex},
\qquad \lim_{t\uparrow1}f(t)=+\infty.
\]
Note that the assumption $F(1)=+\infty$, used to obtain separation,
is not needed for this construction. We denote by $\mathcal G_s$ the
inverse of the fractional Laplacian with zero exterior values. We shall
use its positivity, the comparison principle, the energy formulation and
the regularity of solutions with bounded right-hand side.

\subsection{A positive and finite extremal parameter}

Let $T=\mathcal G_s1$ be the torsion function, and put $M=\|T\|_\infty>0$. Fix any number $b\in(0,1)$ and define
\[
\overline u=\frac bM T.
\]
Then $0\leq\overline u\leq b<1$, and
\[
(-\Delta)^s\overline u=\frac bM
\quad\text{in }\Omega.
\]
If
\begin{equation}\label{eq:branch-small-lambda}
	0<\lambda\leq\frac{b}{Mf(b)},
\end{equation}
monotonicity of $f$ gives
\[
\lambda f(\overline u)\leq\lambda f(b)\leq\frac bM
=(-\Delta)^s\overline u.
\]
Thus $\overline u$ is a regular supersolution, whereas $0$ is a subsolution because $0\leq\lambda f(0)$.

Starting with $v_0=0$, define
\begin{equation}\label{eq:branch-iteration}
	v_{j+1}=\mathcal G_s\bigl(\lambda f(v_j)\bigr),
	\qquad j=0,1,2,\ldots.
\end{equation}
Positivity of $\mathcal G_s$ first gives $v_1\geq v_0$. If $v_j\geq v_{j-1}$, then
\[
\lambda f(v_j)\geq\lambda f(v_{j-1}),
\]
and comparison implies $v_{j+1}\geq v_j$. Similarly, if $v_j\leq\overline u$, then
\[
(-\Delta)^s v_{j+1}=\lambda f(v_j)
\leq\lambda f(\overline u)
\leq(-\Delta)^s\overline u,
\]
so $v_{j+1}\leq\overline u$. Induction therefore proves
\[
0\leq v_0\leq v_1\leq\cdots\leq\overline u\leq b<1.
\]
The monotone limit $u_\lambda$ satisfies the equation: the right-hand sides are bounded by $\lambda f(b)$, so dominated convergence and the continuity of $\mathcal G_s$ give
\[
u_\lambda=\mathcal G_s\bigl(\lambda f(u_\lambda)\bigr).
\]
Regularity for bounded data, followed by interior bootstrap, makes this a classical interior solution with $\|u_\lambda\|_\infty<1$.

Let $\mathcal S$ be the set of positive parameters for which a regular zero-exterior solution exists, and define
\[
\lambda^*=\sup\mathcal S.
\]
The preceding construction shows that $\lambda^*>0$. To prove finiteness, let $\phi_1>0$ be a first Dirichlet eigenfunction, with eigenvalue $\lambda_1$. For any regular solution,
\begin{align*}
	\lambda f(0)\int_\Omega\phi_1\,dx
	&\leq\lambda\int_\Omega f(u)\phi_1\,dx\\
	&=\mathcal E_s(u,\phi_1)\\
	&=\mathcal E_s(\phi_1,u)\\
	&=\lambda_1\int_\Omega u\phi_1\,dx\\
	&\leq\lambda_1\int_\Omega\phi_1\,dx.
\end{align*}
Since $\int_\Omega\phi_1>0$, division yields
\begin{equation}\label{eq:branch-lambda-upper}
	0<\lambda^*\leq\frac{\lambda_1}{f(0)}<\infty.
\end{equation}

If $0<\lambda<\mu$ and a regular solution $u$ exists at $\mu$, then
\[
(-\Delta)^su=\mu f(u)\geq\lambda f(u),
\]
so $u$ is a regular supersolution at $\lambda$. The same iteration constructs a solution at $\lambda$. In particular, for every $\lambda<\lambda^*$ choose $\mu\in\mathcal S$ with $\mu>\lambda$; this proves existence throughout $(0,\lambda^*)$.

\subsection{Minimality and monotonicity}

If $w$ is any nonnegative regular supersolution at $\lambda$, the induction just used shows that every iterate in \eqref{eq:branch-iteration} is bounded above by $w$. Hence its limit satisfies $u_\lambda\leq w$. In particular, $u_\lambda$ is the minimal regular solution. This argument also shows that the limit is independent of the regular supersolution chosen to bound the iteration.

For $0<\lambda<\mu<\lambda^*$, the function $u_\mu$ is a supersolution at $\lambda$, and therefore
\[
u_\lambda\leq u_\mu.
\]
Moreover,
\begin{align*}
	(-\Delta)^s(u_\mu-u_\lambda)
	&=\mu f(u_\mu)-\lambda f(u_\lambda)\\
	&=(\mu-\lambda)f(u_\mu)
	+\lambda\bigl(f(u_\mu)-f(u_\lambda)\bigr)\\
	&\geq(\mu-\lambda)f(0)>0.
\end{align*}
The strong comparison principle gives $u_\mu>u_\lambda$ in $\Omega$.

\subsection{Stability by a positive supersolution and a Picone inequality}

Fix $\lambda<\lambda^*$, choose $\mu\in(\lambda,\lambda^*)$, and set
\[
w=u_\mu-u_\lambda>0\quad\text{in }\Omega.
\]
Convexity of $f$ gives
\[
f(u_\mu)-f(u_\lambda)\geq f'(u_\lambda)(u_\mu-u_\lambda)
=f'(u_\lambda)w.
\]
Thus
\begin{equation}\label{eq:branch-positive-super}
	(-\Delta)^sw
	\geq\lambda f'(u_\lambda)w+(\mu-\lambda)f(0)
	\geq\lambda f'(u_\lambda)w.
\end{equation}
To prove stability we use the following elementary identity, valid for positive numbers $A,B$ and real numbers $C,D$,
\begin{align*}
	&(C-D)^2-(A-B)\left(\frac{C^2}{A}-\frac{D^2}{B}\right)\\
	&\qquad=\frac BA C^2+\frac AB D^2-2CD\\
	&\qquad=\left(\sqrt{\frac BA}C-\sqrt{\frac AB}D\right)^2\geq0.
\end{align*}
Let $\xi\in C_c^\infty(\Omega)$ and $\varepsilon>0$. Apply the preceding scalar inequality with
\[
A=w(x)+\varepsilon,\quad B=w(y)+\varepsilon,
\quad C=\xi(x),\quad D=\xi(y).
\]
After multiplying by the fractional kernel and integrating, we find
\begin{equation}\label{eq:branch-Picone}
	\mathcal E_s\left(w,\frac{\xi^2}{w+\varepsilon}\right)
	\leq\mathcal E_s(\xi,\xi).
\end{equation}
The test $\xi^2/(w+\varepsilon)$ has compact support in $\Omega$ and is admissible. Combining \eqref{eq:branch-positive-super} and \eqref{eq:branch-Picone},
\[
\lambda\int_\Omega f'(u_\lambda)
\frac{w}{w+\varepsilon}\xi^2\,dx
\leq\mathcal E_s(\xi,\xi).
\]
Letting $\varepsilon\downarrow0$, using $w>0$ in $\Omega$ and dominated convergence on the support of $\xi$, gives
\[
\lambda\int_\Omega f'(u_\lambda)\xi^2\,dx
\leq\mathcal E_s(\xi,\xi).
\]
Thus each member of the minimal branch is stable. The Picone test is
admissible because $w\in\widetilde H^s(\Omega)$, the reciprocal
$1/(w+\varepsilon)$ is Lipschitz on its bounded range, and $\xi$ has
compact support. No uniqueness statement about arbitrary stable solutions
is required.

\subsection{Passage to the extremal parameter}

Let $u^*=\lim_{\lambda\uparrow\lambda^*}u_\lambda$. For our purposes
it suffices to consider the case in which
$\sup_{\lambda^*/2<\lambda<\lambda^*}\|u_\lambda\|_\infty\le1-\delta$
for some $\delta>0$. Theorems~\ref{thm:global} and~\ref{thm:no-cr}
give this bound directly in their respective ranges. In the ball,
the monotonicity proved below and \eqref{eq:main-radial-bound} give
$F(\|u_\lambda\|_\infty)\le 2C_{n,s}/\lambda^*$ in the radial range.

Dominated convergence now yields
$\lambda f(u_\lambda)\to\lambda^* f(u^*)$ in $L^2(\Omega)$.
The boundedness of $\mathcal G_s:L^2(\Omega)\to\widetilde H^s(\Omega)$,
which follows from the energy identity and the fractional Poincar\'e
inequality, gives strong energy convergence and
$u^*=\mathcal G_s(\lambda^* f(u^*))$. Likewise, boundedness of $f'$ on
$[0,1-\delta]$ allows passage to the limit in \eqref{eq:intro-stability}.
Thus $u^*$ is a stable energy solution in each of these cases.

\subsection{Radial monotonicity in the ball}

Let us finally see that the minimal solutions in $B_1$ are radially
nonincreasing. By rotation invariance and uniqueness, the solution of
the linear Dirichlet problem is radial whenever its right-hand side is
radial. We claim that if the latter is also nonnegative and radially
nonincreasing, so is the solution.

To verify the latter assertion, let $h\geq0$ be radial and nonincreasing, and let $v=\mathcal G_sh$. Fix $t\in(0,1)$, define the reflection
\[
x^t=(2t-x_1,x_2,\ldots,x_n),
\]
and let $\Sigma_t=\{x_1>t\}$, $D_t=B_1\cap\Sigma_t$. For $x\in D_t$,
\[
|x|^2-|x^t|^2=4t(x_1-t)>0,
\]
so $x^t\in B_1$ and $h(x^t)\geq h(x)$. The antisymmetric function
\[
V_t(x)=v(x^t)-v(x)
\]
satisfies
\[
(-\Delta)^sV_t=h(x^t)-h(x)\geq0\quad\text{in }D_t.
\]
For $x\in\Sigma_t\setminus D_t$, $v(x)=0$ and $v(x^t)\geq0$, so $V_t\geq0$ there.

First take smooth bounded radial nonincreasing data. The relevant antisymmetric maximum principle follows from the kernel. Suppose $V_t$ attained a negative minimum at $x_0\in D_t$. Reflection of the integral over the opposite half-space gives
\begin{align*}
	(-\Delta)^sV_t(x_0)
	&=c_{n,s}\operatorname{PV}\!\int_{\Sigma_t}
	\bigl(V_t(x_0)-V_t(y)\bigr)
	\left(\frac1{|x_0-y|^{n+2s}}
	-\frac1{|x_0-y^t|^{n+2s}}\right)dy\\
	&\quad+2c_{n,s}V_t(x_0)
	\int_{\Sigma_t}\frac{dy}{|x_0-y^t|^{n+2s}}.
\end{align*}
Both $x_0$ and $y$ lie on the same side of the reflecting hyperplane, hence $|x_0-y|\leq|x_0-y^t|$. The first integrand is nonpositive because $x_0$ is a minimum, and the second term is strictly negative. This contradicts $(-\Delta)^sV_t(x_0)\geq0$. Thus $V_t\geq0$. For bounded radial nonincreasing data, extend $h$ by zero and convolve
with nonnegative smooth radial nonincreasing mollifiers. The approximants
are radial nonincreasing by the layer-cake formula, since the volume of
intersection of two balls decreases with the distance between their
centers. They converge in $L^p(B_1)$ for any finite $p> \max\{1,n/(2s)\}$.
Lemma~\ref{lem:pre-green} gives uniform convergence of the solutions,
so the reflection inequality passes to the limit. Choosing $t=(r_1+r_2)/2$ and $x=r_2e_1$ shows that
\[
v(r_1)\geq v(r_2)\quad\text{whenever }0\leq r_1<r_2<1.
\]

In the iteration \eqref{eq:branch-iteration}, $v_0=0$ is radial and nonincreasing. If $v_j$ has these properties, so does $f(v_j)$ because $f$ is nondecreasing. The preservation property just proved therefore gives the same properties for $v_{j+1}$. Passing first to the iteration limit and then to $\lambda\uparrow\lambda^*$ proves that both $u_\lambda$ and $u^*$ are radial and nonincreasing.

Once a uniform gap is known, boundedness of $f(u^*)$ gives classical interior regularity by bootstrap. For bounded right-hand side on a $C^{1,1}$ domain, the zero-exterior solution has the standard fractional boundary behavior \cite{ROSboundary}, in particular $C^s$ regularity on $\mathbb R^n$ and H\"older regularity of $u^*/d^s$ up to the boundary for some positive exponent.

\vspace{2ex}

{\bf Funding}
Jialin Wang was supported by the Jiangxi Provincial Natural Science Foundation (Grant No. 20242BAB26003). Shuijin Zhang was supported by the Science and Technology Research Project of Jiangxi Provincial Department of Education (Grant No. GJJ2401103) and the Special Project for the Training of Early-Career Young Scientific and Technological Talents in Jiangxi Province (Grant No. 20252BEJ730255).

{\bf Author Contribution}
All four authors contributed equally to the mathematical analysis, calculations, and preparation of the manuscript.

{\bf Conflict of Interest}
The authors declare that they have no conflict of interest between each other.

{\bf Data Availability Statement}
All of the data for the research is included in the manuscript.

\end{document}